%% file: Paper1_PartII.tex
\documentclass[11pt]{amsart}
\usepackage[margin=1in]{geometry}
\usepackage{amsmath,amssymb,amsthm,mathrsfs}
\usepackage{booktabs,tabularx,array}
\usepackage{enumitem}
\usepackage[hidelinks,unicode]{hyperref}
\DeclareMathOperator{\gd}{gd}
\DeclareMathOperator{\sech}{sech}
\DeclareMathOperator{\trdeg}{trdeg}

\DeclareMathOperator{\artanh}{artanh}
\DeclareMathOperator{\sgn}{sgn}
\newcommand{\Qbar}{\overline{\mathbb{Q}}}
\newcommand{\Q}{\mathbb{Q}}
\newcommand{\Z}{\mathbb{Z}}
\newcommand{\R}{\mathbb{R}}
\newcommand{\C}{\mathbb{C}}

\newtheorem{theorem}{Theorem}[section]
\newtheorem{lemma}[theorem]{Lemma}
\newtheorem{proposition}[theorem]{Proposition}
\newtheorem{corollary}[theorem]{Corollary}
\newtheorem{conjecture}[theorem]{Conjecture}
\theoremstyle{definition}
\newtheorem{definition}[theorem]{Definition}
\newtheorem{example}[theorem]{Example}
\theoremstyle{remark}
\newtheorem{remark}[theorem]{Remark}
\numberwithin{equation}{section}
\begin{document}

\title[Odd zeta values and the secant kernel, II]
{Odd zeta values and the secant kernel, II:\\ Euler--secant moment constants and the arithmetic of Gudermann pairs}

\author{Jesse D.\ Wei}
\address{Department of Computer Science, University of North Carolina, Chapel Hill,
NC 27599, USA}
\email{jesse@cs.unc.edu}

\author{Guo Wei}
\address{Department of Mathematics and Computer Science, University of North Carolina at
Pembroke, Pembroke, NC 28372, USA}
\email{guo.wei@uncp.edu}


\begin{abstract}
\input{abstract}
\end{abstract}

\maketitle
\tableofcontents

\input{sec1_intro}

\input{sec2_prelim}
\input{sec3_intrep}
\input{sec5_Cr}
\input{sec6_nonelem}
\input{sec8_gd}
\input{sec9_conj}
\input{sec_concl}

\appendix
\input{appA_numerics}
\input{appB_tools}

\section*{Acknowledgments}
\input{ack}

\input{refs}
\end{document}

%% file: abstract.tex
In Part I we obtained, for every $n\ge1$, the representation
$\zeta(2n+1)=\frac{1}{1-2^{-(2n+1)}}\cdot\frac{2}{\pi}\int_0^{\pi/2}P_{2n}(t)\sec t\,dt$, where
$P_{2n}(t)=\sum_{r=0}^{n}(-1)^r\beta(2n+1-2r)\frac{t^{2r}}{(2r)!}$ and $\beta$ is the Dirichlet
beta function. We now decompose each $\zeta(2n+1)$ by introducing the Euler--secant moment
constants
$C_r=\int_0^{\pi/2}\bigl(t^{2r}-(\frac{\pi}{2})^{2r}\bigr)\sec t\,dt=-2r\int_0^{\pi/2}t^{2r-1}\gd^{-1}(t)\,dt$,
where $\gd^{-1}(t)=\log(\sec t+\tan t)$. We prove that $\zeta(2n+1)$ is an explicit
$\Q[\pi^2]$-linear combination of $C_1,\dots,C_n$ with nonzero rational leading coefficient;
for instance, $\zeta(3)=-\frac27C_1$ and $\zeta(5)=-\frac{\pi^2}{31}C_1+\frac{2}{93}C_2$.
Conversely, each $C_r$ is an explicit $\Q[\pi^2]$-linear combination of
$\zeta(3),\dots,\zeta(2r+1)$ with nonzero rational leading coefficient. We give a beta series
and an exponentially convergent series for $C_r$:
\begin{align*}
C_r&=\frac{\pi^{2r}}{2^{2r-1}}\sum_{m=0}^{\infty}
\Bigl(\frac{1}{2m+2r+1}-\frac{1}{2m+1}\Bigr)\beta(2m+1)\\
&=-\Bigl(\frac{\pi}{2}\Bigr)^{2r}\Bigl(2H_{2r}-H_r
-4r\sum_{m=0}^{\infty}\frac{1-\beta(2m+1)}{(2m+1)(2m+2r+1)}\Bigr),
\end{align*}
where $H_k=1+\frac12+\dots+\frac1k$ is the $k$th harmonic number. Using Liouville's theorem on
integration in finite terms and a residue argument, we prove that $P_{2n}(t)\sec t$ has no
elementary antiderivative. The weighted mean value theorem gives a unique
$\xi_r\in(0,\frac{\pi}{2})$ with $C_r=-(\frac{\pi}{2})^{2r}\gd^{-1}(\xi_r)$; thus
$\gd^{-1}(\xi_r)$ is the expression in large parentheses in the second series for $C_r$.
We develop the arithmetic of Gudermann pairs $x=\gd(y)$ and classify which combinations of algebraic and transcendental
coordinates they can have. Unconditionally, at least one of $\xi_r$ and $\gd^{-1}(\xi_r)$ (equivalently,
$C_r/\pi^{2r}$) is transcendental; under Schanuel's conjecture the classification is complete,
and if $C_r$ is algebraic then $\xi_r$ is transcendental. The same argument applied to the
whole integral gives points $\eta_n$ with
$\gd^{-1}(\eta_n)=\frac{\pi}{2}\lambda(2n+1)/\beta(2n+1)$, where
$\lambda(s)=(1-2^{-s})\zeta(s)$; these points reformulate the open question of whether
$\zeta(2n+1)$ and $\beta(2n+1)$ are linearly independent over $\Q$. The Kontsevich--Zagier
period conjecture implies that every $C_r$ is transcendental. Proofs of Schanuel's conjecture
and of the algebraic independence of $\pi,\zeta(3),\zeta(5),\dots$ were announced in December
2026 in unrefereed preprints with Lean formalizations; we keep our statements conditional and
record what follows if these proofs are accepted, including the algebraic independence of
$\pi,C_1,C_2,\dots$, the transcendence of every $\zeta(2n+1)/\pi^{2n+1}$, and the transcendence
over $\Q(\pi)$ of the sums in both series for $C_r$ above, although each of their terms lies in
$\Q(\pi)$. The transcendence
of the points $\xi_r$ and $\eta_n$ remains open. Finally, as $r\to\infty$,
$\gd^{-1}(\xi_r)=H_{2r}+\log\frac4\pi-\frac{\pi^2}{24(2r+1)(2r+2)}+O(r^{-4})$.

%% file: sec1_intro.tex
\section{Introduction}\label{sec:intro}

\subsection{Background}
The values $\zeta(2n)$ are rational multiples of $\pi^{2n}$ by Euler's formula, hence
transcendental, whereas for the odd values $\zeta(3),\zeta(5),\dots$ no closed form is known and
little is proved. We recall only the landmarks; Part~I \cite{WeiI} gives a fuller account.
Ap\'ery proved $\zeta(3)$ irrational \cite{Apery} (see also \cite{vdPoorten,Beukers79}), and in
2026 Fauzan posted a proof, by Hankel determinants, that $\zeta(5)$ is irrational
\cite{Fauzan}; the proof has been machine-checked \cite{AFPzeta5}. Infinitely many odd values are
irrational \cite{Rivoal,BallRivoal}, at least one of $\zeta(5),\dots,\zeta(11)$ is irrational
\cite{Zudilin}, and the counts of irrational values and of linearly independent values were
improved in \cite{FSZ,LaiYu,Lai26,Fischler26} and, using Fauzan's method, in \cite{FLSZ}; the
same method yields the linear independence of $1,\zeta(3),\zeta(4)$ \cite{Lai134}. Related
advances include Brown's moduli-space approach \cite{Brown16} and the theorem of Calegari,
Dimitrov and Tang on $1,\zeta(2),L(2,\chi_{-3})$ \cite{CDT}. The period conjecture \cite{KZ} and
its motivic forms \cite{Andre,Brown,HuberMS} predict that $\pi,\zeta(3),\zeta(5),\dots$ are
algebraically independent. Until December 2026 no odd zeta value was known to be
transcendental. In December 2026 OpenAI posted preprints claiming proofs of this algebraic
independence \cite{OAIzeta} and of Schanuel's conjecture \cite{OAISchanuel}, both resting on an
orbit bound for periods under the $2$-adic Galois monodromy group \cite{OAImono}. The Lean
statements of the main theorems have been compiled and checked independently
\cite{SutherlandSchanuel,SutherlandZeta}, but the manuscripts have not been refereed; see
Remark~\ref{rem:status}.

Series and integral representations of odd zeta values are numerous; see Ramanujan's formula
and its extensions \cite{BerndtII,Grosswald70,Grosswald72,BerndtStraub}, rapidly convergent
series \cite{CvijovicKlinowski,Srivastava99,Katsurada,BBC}, and the tables
\cite{SrivastavaChoi,GR}. In Part~I \cite{WeiI} the discrete cosine transform of type~IV led to
cyclotomic approximants of $\zeta(2n+1)$ and, in the limit, to an integral against the secant
kernel. This paper is about that integral: how it decomposes along new constants, why its
antiderivatives are not elementary, and what can be said about the arithmetic of the mean value
points it defines.

\subsection{The integral representation}
For $n\ge0$ let
\[
  P_{2n}(t)=\sum_{r=0}^{n}(-1)^r\beta(2n+1-2r)\frac{t^{2r}}{(2r)!},
\]
so that $P_0=\beta(1)=\frac{\pi}{4}$ and $P_2(t)=\beta(3)-\beta(1)\frac{t^2}{2}$. For $|t|\le\frac{\pi}{2}$,
$P_{2n}$ is the sum of the cosine series
$\sum_{\ell\ge1}(-1)^{\ell-1}\cos((2\ell-1)t)/(2\ell-1)^{2n+1}$ (Lemma~\ref{lem:P-fourier}). Our
starting point is the following representation, proved in Part~I as the limit of
cyclotomic approximants and recalled with a direct proof in Section~\ref{sec:intrep}.

\begin{theorem}[Theorem~\ref{thm:intrep}]\label{thm:A}
For every $n\ge1$,
\[
  \zeta(2n+1)=\frac{1}{1-2^{-(2n+1)}}\cdot\frac{2}{\pi}\int_0^{\pi/2}P_{2n}(t)\sec t\,dt .
\]
\end{theorem}

For $n=1$ the representation reads
$\zeta(3)=\frac{1}{14}\int_0^{\pi/2}(\pi^2-4t^2)\sec t\,dt$. This identity can be deduced from
classical evaluations of $\int_0^{\pi/2}x^k/\sin x\,dx$ (Remark~\ref{rem:classical}), and we
make no claim of priority for the representation itself; the contributions of this paper
lie in the structure of the integrals and in the arithmetic analysis that follows.

\subsection{The Euler--secant moment constants}
The polynomial $P_{2n}$ vanishes at $\frac{\pi}{2}$, so
$P_{2n}(t)=\sum_{r\ge1}(-1)^r\beta(2n+1-2r)\bigl(t^{2r}-(\frac{\pi}{2})^{2r}\bigr)/(2r)!$, and
the integral in Theorem~\ref{thm:A} decomposes along the constants
\[
  C_r=\int_0^{\pi/2}\Bigl(t^{2r}-\bigl(\tfrac{\pi}{2}\bigr)^{2r}\Bigr)\sec t\,dt
     =-2r\int_0^{\pi/2}t^{2r-1}\log(\sec t+\tan t)\,dt ,
\]
which we call the Euler--secant moment constants.

\begin{theorem}[Theorems~\ref{thm:convolution}, \ref{thm:Cr-inverse}, \ref{thm:beta-series}]\label{thm:B}
For $n\ge1$,
\[
  \int_0^{\pi/2}P_{2n}(t)\sec t\,dt=\sum_{r=1}^{n}(-1)^r\frac{\beta(2n+1-2r)}{(2r)!}\,C_r .
\]
Conversely, with $\lambda(s)=(1-2^{-s})\zeta(s)$,
\[
  C_r=-4r\sum_{j=1}^{r}(-1)^{j+1}\frac{(2r-1)!}{(2r-2j)!}
      \Bigl(\frac{\pi}{2}\Bigr)^{2r-2j}\lambda(2j+1),
\]
so the constants $C_1,\dots,C_r$ and the values $\zeta(3),\dots,\zeta(2r+1)$ span the same
$\Q[\pi^2]$-module. Moreover
\begin{align*}
  C_r&=\frac{\pi^{2r}}{2^{2r-1}}\sum_{m\ge0}
      \Bigl(\frac{1}{2r+2m+1}-\frac{1}{2m+1}\Bigr)\beta(2m+1)\\
     &=-2\Bigl(\frac{\pi}{2}\Bigr)^{2r}\sum_{k=0}^{r-1}\frac{1}{2k+1}
      -\frac{r\pi^{2r}}{2^{2r-2}}\sum_{m\ge0}\frac{\beta(2m+1)-1}{(2m+1)(2m+2r+1)},
\end{align*}
where the last series converges geometrically with ratio $\frac19$.
\end{theorem}

In particular,
\[
  \zeta(3)=-\tfrac27C_1,\qquad
  \zeta(5)=\tfrac{7\pi^2}{62}\zeta(3)+\tfrac{2}{93}C_2,\qquad
  \zeta(7)=\tfrac{31\pi^2}{254}\zeta(5)-\tfrac{7\pi^4}{3048}\zeta(3)-\tfrac{4}{5715}C_3 .
\]
Because the change of basis between $\{C_r\}$ and $\{\zeta(2j+1)\}$ is triangular with
nonzero diagonal, every arithmetic statement about the $C_r$ over $\Q(\pi)$ is equivalent
to one about odd zeta values; the constants $C_r$ are a convenient coordinate system, not
new transcendental constants.

\begin{theorem}[Theorem~\ref{thm:nonelem}]\label{thm:C}
For a polynomial $Q\in\C[t]$, the indefinite integral $\int Q(t)\sec t\,dt$ is elementary
if and only if $Q$ is constant. In particular $\int P_{2n}(t)\sec t\,dt$ and
$\int t^{2r-1}\log(\sec t+\tan t)\,dt$ $(r\ge1)$ are not elementary.
\end{theorem}
The proof combines Liouville's theorem on integration in finite terms with a residue
computation at $e^{it}=i$, in the spirit of the Risch algorithm.

\subsection{Mean value points and Gudermann pairs}
Since $\gd^{-1}(t)=\log(\sec t+\tan t)$ is continuous and increasing on $[0,\frac{\pi}{2})$,
the weighted mean value theorem gives a unique $\xi_r\in(0,\frac{\pi}{2})$ with
\[
  C_r=-\Bigl(\frac{\pi}{2}\Bigr)^{2r}\gd^{-1}(\xi_r).
\]
The pair $(\xi_r,\gd^{-1}(\xi_r))$ is an instance of a \emph{Gudermann pair} $(x,y)$,
$x=\gd(y)$, $y=\gd^{-1}(x)$, on the curve $\sin x=\tanh y$. We study the arithmetic of such
pairs together with $z_r=-y(\frac{\pi}{2})^{2r}$, which for $x=\xi_r$ equals $C_r$.

\begin{theorem}[Section~\ref{sec:gd}]\label{thm:D}
Let $(x,y)$ be a Gudermann pair with $y>0$.
\begin{enumerate}
  \item $x$ and $y$ are never both algebraic. If one of $\sin x$, $\cos x$, $\tan x$,
        $e^{ix}$, $e^{y}$ is algebraic, then both $x$ and $y$ are transcendental.
  \item Of the eight combinations of algebraic/transcendental for $(x,y,z_r)$, three are
        impossible, three occur, and of the remaining two at least one occurs
        (Table~\ref{tab:gd-pair}).
  \item At least one of $\xi_r$ and $\gd^{-1}(\xi_r)$ is transcendental (equivalently, of $\xi_r$
        and $C_r/\pi^{2r}$, since $C_r/\pi^{2r}=-4^{-r}\gd^{-1}(\xi_r)$).
  \item Assume Schanuel's conjecture. If $x$ is algebraic, then $\pi$, $y$, $e^{y}$ are
        algebraically independent. Consequently, if $C_r$ is algebraic (or merely algebraic
        over $\Q(\pi)$), then $\xi_r$ is transcendental.
\end{enumerate}
\end{theorem}

\begin{theorem}[Proposition~\ref{prop:xi-asymp}]\label{thm:E}
As $r\to\infty$,
\[
  \gd^{-1}(\xi_r)=-\Bigl(\frac{2}{\pi}\Bigr)^{2r}C_r
  =H_{2r}+\log\frac4\pi-\frac{\pi^2}{24(2r+1)(2r+2)}+O(r^{-4}),
\]
where $H_{2r}$ is the harmonic number, and
$\frac{\pi}{2}-\xi_r\sim\frac{\pi}{2}\cdot\frac{e^{-\gamma}}{2r}$.
\end{theorem}

The same mean value argument applies to the integral of $P_{2n}(t)\sec t$ itself. After one
integration by parts, $\int_0^{\pi/2}P_{2n}(t)\sec t\,dt=\int_0^{\pi/2}(-P_{2n}'(t))\gd^{-1}(t)\,dt$ with a
positive weight of total mass $\beta(2n+1)$. This ties the mean value points to the open question
whether $\zeta(2n+1)$ and $\beta(2n+1)=L(2n+1,\chi_{-4})$ are linearly independent over $\Q$, that
is, whether $L_n=\lambda(2n+1)/\pi^{2n+1}$, the limit of the cyclotomic approximants of Part~I, is
irrational.

\begin{theorem}[Subsections~\ref{subsec:eta} and~\ref{subsec:Ln-equiv}]\label{thm:F}
Let $n\ge1$.
\begin{enumerate}
  \item There is a unique $\eta_n\in(0,\frac{\pi}{2})$ with
        $\gd^{-1}(\eta_n)=\frac{\pi}{2}\,\lambda(2n+1)/\beta(2n+1)=\kappa_n\,\zeta(2n+1)/\pi^{2n}$,
        $\kappa_n\in\Q^\times$; $\eta_1=\xi_1$, and $\eta_n\to\gd(\frac{\pi}{2})$ as $n\to\infty$.
  \item At least one of $\eta_n$ and $\zeta(2n+1)/\pi^{2n}$ is transcendental. Under Schanuel's
        conjecture, if $L_n$ is rational, then $\eta_n$ is transcendental.
  \item $L_n$ is irrational if and only if $\eta_n\notin\gd(\Q\pi)$, a countable dense subset of
        $(0,\frac{\pi}{2})$.
  \item The integral representations of Talla Waffo \cite{TallaWaffo} are moments of
        $1/\gd^{-1}$, whereas ours are moments of $\gd^{-1}$; his span conjecture is equivalent to
        $1\notin\operatorname{span}_\Q\{L_1,L_2,\dots\}$.
\end{enumerate}
Numerically, a relation $a\,\zeta(3)=b\,\pi^3$ has no solution in integers with
$0<|a|\le10^{290}$ (Remark~\ref{rem:Ln-cf}).
\end{theorem}

\subsection{Conditional results}
We separate carefully what is proved, what follows from Schanuel's conjecture, and
what follows from period conjectures. Schanuel's conjecture governs exponentials and
logarithms and drives Theorem~\ref{thm:D}(4); it is not known to imply the transcendence of
$\zeta(3)$, and hence it does not decide the arithmetic nature of $C_r$. The
Kontsevich--Zagier period conjecture implies that every $C_r$ is transcendental
(Section~\ref{sec:conj}). Throughout, results that depend on a conjecture are marked as
such in their statements.

Both conjectures that we use were claimed to be proved in December 2026
\cite{OAISchanuel,OAIzeta} (Remark~\ref{rem:status}). We keep our results in conditional form,
and Subsection~\ref{subsec:claimed} collects what they give if these proofs are accepted:
$\pi$ and all the $C_r$ are algebraically independent, every $L_n=\lambda(2n+1)/\pi^{2n+1}$ is
transcendental, Talla Waffo's conjecture holds, and the classification of Gudermann pairs is
complete. The transcendence of the points $\xi_r$ and $\eta_n$ remains open in either case. The
unconditional results of the paper do not depend on these preprints.

\subsection{Organization}
Section~\ref{sec:prelim} collects notation and tools, and Section~\ref{sec:intrep} recalls the
integral representation. Section~\ref{sec:Cr} studies the constants $C_r$ and
Section~\ref{sec:nonelem} proves the non-elementarity result. Section~\ref{sec:gd} develops the
arithmetic of Gudermann pairs and of the points $\xi_r$, within a general framework for
intermediate and mean value points; its last two subsections treat the points $\eta_n$ and
equivalent formulations of the irrationality of $L_n$. Section~\ref{sec:conj} discusses conditional results and the consequences of
the claimed proofs, and Section~\ref{sec:concl} lists open problems. Appendix~\ref{app:numerics} contains numerical data
and Appendix~\ref{app:aux} two auxiliary facts.

%% file: sec2_prelim.tex
\section{Preliminaries}\label{sec:prelim}

\subsection{Dirichlet series and Euler numbers}
For $\Re s>1$ we use
\[
  \lambda(s)=\sum_{\ell\ge1}\frac{1}{(2\ell-1)^s}=(1-2^{-s})\zeta(s),\qquad
  \beta(s)=\sum_{\ell\ge1}\frac{(-1)^{\ell-1}}{(2\ell-1)^s},
\]
and $\beta(1)=\frac{\pi}{4}$. The Euler numbers $E_{2m}$ are defined by
\[
  \sec t=\sum_{m\ge0}\frac{|E_{2m}|}{(2m)!}\,t^{2m},\qquad |t|<\frac{\pi}{2},
\]
with $|E_0|,|E_2|,|E_4|,|E_6|,\dots=1,1,5,61,\dots$; all coefficients are positive. The
values of $\beta$ at odd integers are rational multiples of odd powers of $\pi$:
\begin{equation}\label{eq:beta-odd}
  \beta(2m+1)=\frac{|E_{2m}|}{4^{m+1}(2m)!}\,\pi^{2m+1},\qquad m\ge0,
\end{equation}
so $\beta(1)=\frac{\pi}{4}$, $\beta(3)=\frac{\pi^3}{32}$, $\beta(5)=\frac{5\pi^5}{1536}$. In
particular $\beta(2m+1)/\pi^{2m+1}\in\Q$. Equivalently,
\begin{equation}\label{eq:euler-beta}
  \frac{|E_{2m}|}{(2m)!}\Bigl(\frac{\pi}{2}\Bigr)^{2m+1}=2\beta(2m+1).
\end{equation}
Since $1-3^{-s}\le\beta(s)\le1$ for real $s\ge1$, we have $0\le1-\beta(2m+1)\le3^{-2m-1}$.

\subsection{The Gudermannian function}\label{subsec:gd-prelim}
The Gudermannian function $\gd:\R\to(-\frac{\pi}{2},\frac{\pi}{2})$ is defined by
$\gd(y)=\int_0^y\sech t\,dt$; it is odd and strictly increasing. Its inverse is
\[
  \gd^{-1}(x)=\int_0^x\sec t\,dt=\log(\sec x+\tan x)
  =\log\tan\Bigl(\frac{\pi}{4}+\frac{x}{2}\Bigr)=\artanh(\sin x),
  \qquad |x|<\frac{\pi}{2}.
\]

\begin{proposition}\label{prop:gd-forms}
For every $y\in\R$,
\begin{align*}
  \gd(y)&=\arctan(\sinh y)=\arcsin(\tanh y)=2\arctan(e^{y})-\frac{\pi}{2}\\
        &=2\arctan\Bigl(\tanh\frac{y}{2}\Bigr)=\sgn(y)\arccos(\sech y)
         =-i\log(\sech y+i\tanh y).
\end{align*}
Moreover, $\gd(ix)=i\gd^{-1}(x)$ for $|x|<\frac{\pi}{2}$, and the expansions
\[
  \gd(y)=\sum_{m\ge0}\frac{E_{2m}}{(2m+1)!}y^{2m+1},\qquad
  \gd^{-1}(x)=\sum_{m\ge0}\frac{|E_{2m}|}{(2m+1)!}x^{2m+1}
\]
hold for $|y|<\frac{\pi}{2}$ and $|x|<\frac{\pi}{2}$, respectively.
\end{proposition}

\begin{proof}
Each of the first four expressions vanishes at $0$ and has derivative $\sech y$; for
instance $\frac{d}{dy}\arctan(\sinh y)=\cosh y/(1+\sinh^2y)=\sech y$ and
$\frac{d}{dy}2\arctan(e^y)=2e^y/(1+e^{2y})=\sech y$. The arccos form follows from
$\cos\gd(y)=\sech y$ and the sign of $\gd(y)$, and the logarithmic form from
$e^{i\gd(y)}=\cos\gd(y)+i\sin\gd(y)=\sech y+i\tanh y$ together with
$|\gd(y)|<\frac{\pi}{2}$. The series are obtained by integrating
$\sech t=\sum E_{2m}t^{2m}/(2m)!$ and $\sec t=\sum|E_{2m}|t^{2m}/(2m)!$ term by term, and
the rotation identity follows by comparing them.
\end{proof}

\begin{definition}\label{def:gd-pair}
A \emph{Gudermann pair} is a pair $(x,y)$ of real numbers with $y>0$ and $x=\gd(y)$,
equivalently $0<x<\frac{\pi}{2}$ and $y=\gd^{-1}(x)$.
\end{definition}

For a Gudermann pair,
\begin{equation}\label{eq:gd-dictionary}
  \sin x=\tanh y,\quad \cos x=\sech y,\quad \tan x=\sinh y,\quad \sec x=\cosh y,
\end{equation}
\begin{equation}\label{eq:gd-exp}
  e^{y}=\sec x+\tan x,\qquad e^{ix}=\sech y+i\tanh y .
\end{equation}
With $u=e^{ix}$ and $v=e^{2y}$, the relation $\sin x=\tanh y$ becomes
\begin{equation}\label{eq:gd-uv}
  (u^2-1)(v+1)-2iu(v-1)=0,
\end{equation}
a polynomial relation with algebraic coefficients in which the coefficient $v+1$ of $u^2$
does not vanish.

\subsection{Transcendence tools}
\begin{lemma}\label{lem:tools}
\begin{enumerate}
  \item[(a)] \emph{(Hermite--Lindemann)} If $\alpha\neq0$ is algebraic, then $e^{\alpha}$ is
        transcendental; equivalently, every value of $\log\beta$ with $\beta\ne0,1$
        algebraic is transcendental.
  \item[(b)] \emph{(Lindemann--Weierstrass)} If $\alpha_1,\dots,\alpha_n$ are algebraic and
        linearly independent over $\Q$, then $e^{\alpha_1},\dots,e^{\alpha_n}$ are
        algebraically independent over $\Qbar$. Equivalently (Baker's form), if
        $\gamma_1,\dots,\gamma_N$ are distinct algebraic numbers and
        $\sum_j b_je^{\gamma_j}=0$ with $b_j\in\Qbar$, then all $b_j=0$.
  \item[(c)] \emph{(Gelfond--Schneider)} If $a\ne0,1$ and $b\notin\Q$ are algebraic, then every
        value of $a^b$ is transcendental. In particular $e^{\pi}=(-1)^{-i}$ is
        transcendental.
  \item[(d)] \emph{(Baker)} If $\alpha_1,\dots,\alpha_n$ are nonzero algebraic numbers and
        $\log\alpha_1,\dots,\log\alpha_n$ are linearly independent over $\Q$, then
        $1,\log\alpha_1,\dots,\log\alpha_n$ are linearly independent over $\Qbar$.
\end{enumerate}
\end{lemma}

See \cite{Baker} for proofs.

\subsection{Conjectures}\label{subsec:conjectures}
We use two conjectures, and we always say explicitly when we do.

\begin{conjecture}[Schanuel; see \cite{Lang}]\label{conj:schanuel}
If $z_1,\dots,z_n\in\C$ are linearly independent over $\Q$, then
\[
  \trdeg_{\Q}\Q(z_1,\dots,z_n,e^{z_1},\dots,e^{z_n})\ge n .
\]
\end{conjecture}

\begin{conjecture}[Period conjecture, consequence used here]\label{conj:period}
The numbers $\pi,\zeta(3),\zeta(5),\zeta(7),\dots$ are algebraically independent over $\Q$.
\end{conjecture}

Conjecture~\ref{conj:period} is a consequence of the period conjecture of Kontsevich and
Zagier \cite{KZ} (every polynomial relation among periods follows from additivity,
change of variables and Stokes' formula), and of Grothendieck's period conjecture for
mixed Tate motives over $\Z$ together with Brown's structure theorem
\cite{Andre,Brown,HuberMS}.
We use only the statement above, which is the weakest form our arguments need.
Schanuel's conjecture is not known to imply Conjecture~\ref{conj:period}, or even the
transcendence of $\zeta(3)$.

\begin{remark}[Status of Conjectures~\ref{conj:schanuel} and~\ref{conj:period}, December 2026]\label{rem:status}
OpenAI has posted preprints claiming proofs of both conjectures: Schanuel's conjecture in
\cite{OAISchanuel}, and in \cite{OAIzeta} the algebraic independence of
$\pi,\zeta(3),\zeta(5),\dots$ over $\Qbar$. In particular, no odd zeta value would admit an Euler-type formula: $\zeta(2n+1)$ would not be algebraic over $\Q(\pi,\zeta(3),\dots,\zeta(2n-1))$. The independence statement is equivalent to Conjecture~\ref{conj:period}: multiplying a nonzero polynomial over a number field by its images under the other embeddings of that field into $\Qbar$ gives a nonzero polynomial over $\Q$ that vanishes wherever the original one does.
The second proof shows that the period map on Brown's algebra of motivic multiple zeta values
\cite{Brown}, which sends each motivic value $\zeta^{\mathfrak m}(u)$ to the number $\zeta(u)$, is injective over $\Qbar$. The motivic values $\zeta^{\mathfrak m}(2),\zeta^{\mathfrak m}(3),\zeta^{\mathfrak m}(5),\dots$ were already known to be algebraically independent \cite{Brown}; injectivity transfers this to the numbers. The main input of the proof is an orbit bound \cite{OAImono}: every
polynomial relation over $\Qbar$ among the entries of a period matrix also holds on its orbit
under the connected $2$-adic Galois monodromy group. The same argument gives the Hoffman basis
and Zagier's dimension formula for multiple zeta values. Lean formalizations of the main
statements accompany the preprints. Sutherland has compiled them and checked them with several
independent kernels; they use only the standard axioms \cite{SutherlandSchanuel,SutherlandZeta}.
As of this writing the manuscripts have not been refereed, and the verification pages state that
whether the formal statements say what the papers claim is a separate question, not settled by
these checks. We therefore keep both statements as conjectures. Every result that assumes one of
them says so, and Subsection~\ref{subsec:claimed} lists what becomes unconditional if the proofs
are accepted.
\end{remark}

%% file: sec3_intrep.tex
\section{The integral representation of $\zeta(2n+1)$}\label{sec:intrep}

We recall from Part~I \cite{WeiI} the polynomials $P_{2n}$ and the representation of
$\zeta(2n+1)$ on which everything below rests. Proofs are given in Part~I; we repeat only the
short termwise argument for Theorem~\ref{thm:intrep}, since its two ingredients are used again
in Sections~\ref{sec:Cr} and~\ref{sec:gd}.

For $n\ge0$ let
\[
  P_{2n}(t)=\sum_{r=0}^{n}(-1)^r\beta(2n+1-2r)\frac{t^{2r}}{(2r)!},
\]
so that $P_0=\beta(1)=\frac{\pi}{4}$ and $P_2(t)=\beta(3)-\beta(1)\frac{t^2}{2}$.

\begin{lemma}[{\cite[Lemma~3.1]{WeiI}}]\label{lem:P-fourier}
For $n\ge1$ and $|t|\le\frac{\pi}{2}$, and for $n=0$ and $|t|<\frac{\pi}{2}$,
\[
  P_{2n}(t)=\sum_{\ell\ge1}(-1)^{\ell-1}\frac{\cos\bigl((2\ell-1)t\bigr)}{(2\ell-1)^{2n+1}} .
\]
In particular $P_{2n}\bigl(\frac{\pi}{2}\bigr)=0$ for $n\ge1$.
\end{lemma}

The proof in \cite{WeiI} compares the two sides through the differential equation
$P_{2n}''=-P_{2n-2}$, the square wave giving the case $n=0$.

\begin{lemma}\label{lem:sec-cos}
For $\ell\ge1$ and $0\le t<\frac{\pi}{2}$,
\[
  \Bigl|\frac{\cos((2\ell-1)t)}{\cos t}\Bigr|\le2\ell-1,\qquad
  \int_0^{\pi/2}\frac{\cos((2\ell-1)t)}{\cos t}\,dt=(-1)^{\ell-1}\frac{\pi}{2}.
\]
\end{lemma}

\begin{proof}
With $u=\frac{\pi}{2}-t$ the quotient is $(-1)^{\ell-1}\sin((2\ell-1)u)/\sin u
=(-1)^{\ell-1}\bigl(1+2\sum_{j=1}^{\ell-1}\cos(2ju)\bigr)$, which gives both statements.
\end{proof}

\begin{theorem}[{\cite[Theorem~4.5]{WeiI}}]\label{thm:intrep}
For every $n\ge1$,
\[
  I_n:=\int_0^{\pi/2}P_{2n}(t)\sec t\,dt=\frac{\pi}{2}\,\lambda(2n+1),
\]
and hence
\[
  \zeta(2n+1)=\frac{1}{1-2^{-(2n+1)}}\cdot\frac{2}{\pi}\int_0^{\pi/2}P_{2n}(t)\sec t\,dt .
\]
\end{theorem}

\begin{proof}
By the two lemmas, $P_{2n}(t)\sec t=\sum_\ell(-1)^{\ell-1}(2\ell-1)^{-2n-1}\cos((2\ell-1)t)/\cos t$,
and the $\ell$-th term is bounded by $(2\ell-1)^{-2n}$, which is summable for $n\ge1$. Dominated
convergence allows termwise integration, and each term contributes
$\frac{\pi}{2}(2\ell-1)^{-2n-1}$.
\end{proof}

In Part~I the same identity is the limit of the cyclotomic sums $S_{n,m}$, which are
$\frac{2}{\pi}$ times midpoint Riemann sums of $I_n$ and satisfy
$0<\lambda(2n+1)-S_{n,m}\le(4m-1)^{-2n}/(2n)$ \cite[Theorem~3.9]{WeiI}.

\begin{example}\label{ex:intrep-small}
For $n=1$ the representation reads
$\zeta(3)=\frac{1}{14}\int_0^{\pi/2}(\pi^2-4t^2)\sec t\,dt$, the integral being
$16.82879664423\ldots$; the cases $n=2,3$ are written out in \cite[Example~4.6]{WeiI}.
\end{example}

\begin{remark}[Relation with classical integrals]\label{rem:classical}
The substitution $t=\frac{\pi}{2}-x$ turns the case $n=1$ into $\int_0^{\pi/2}(4\pi x-4x^2)\,dx/\sin x$, and
the classical values $\int_0^{\pi/2}x\,dx/\sin x=2G$ and
$\int_0^{\pi/2}x^2\,dx/\sin x=2\pi G-\frac72\zeta(3)$ \cite{GR}, with $G$ Catalan's constant,
recover $14\zeta(3)$. For general $n$ the zero of $P_{2n}$ at $\frac{\pi}{2}$ cancels the values
of $\beta$ at even arguments that occur in the separate integrals $\int_0^{\pi/2}x^k\,dx/\sin x$;
see \cite[Remark~4.7]{WeiI}. We claim no priority for Theorem~\ref{thm:intrep}; in this paper
it serves as the starting point for the constants $C_r$.
\end{remark}

\begin{remark}
Although the integrand of $I_1$ is bounded, the integral cannot be split into
$\pi^2\int_0^{\pi/2}\sec t\,dt$ and $4\int_0^{\pi/2}t^2\sec t\,dt$: each diverges logarithmically
at $\frac{\pi}{2}$. Section~\ref{sec:Cr} organizes these divergent pieces into the convergent
constants $C_r$.
\end{remark}

%% file: sec5_Cr.tex
\section{The Euler--secant moment constants}\label{sec:Cr}

Throughout this section $g=\gd^{-1}$, so $g(t)=\log(\sec t+\tan t)$ for $0\le t<\frac{\pi}{2}$.

\subsection{Definition and first properties}

\begin{definition}\label{def:Cr}
For $r\ge1$, the \emph{Euler--secant moment constant} is
\[
  C_r=\int_0^{\pi/2}\Bigl(t^{2r}-\Bigl(\frac{\pi}{2}\Bigr)^{2r}\Bigr)\sec t\,dt .
\]
\end{definition}

The integrand is negative on $[0,\frac{\pi}{2})$ and bounded: as $t\to\frac{\pi}{2}^-$ it tends
to $-2r(\frac{\pi}{2})^{2r-1}$. Hence $C_r$ is well defined and $C_r<0$.

\begin{proposition}[Mellin form]\label{prop:Cr-mellin}
For $r\ge1$,
\[
  C_r=-2r\int_0^{\pi/2}t^{2r-1}g(t)\,dt .
\]
\end{proposition}

\begin{proof}
Integrate by parts on $[0,\frac{\pi}{2}-\varepsilon]$ with $u=t^{2r}-(\frac{\pi}{2})^{2r}$ and
$dv=\sec t\,dt$, $v=g$. The boundary term
$\bigl(t^{2r}-(\frac{\pi}{2})^{2r}\bigr)g(t)$ vanishes at $t=0$, and at
$t=\frac{\pi}{2}-\varepsilon$ it is $O(\varepsilon\log\frac1\varepsilon)\to0$, because
$g(\frac{\pi}{2}-\varepsilon)=\log\cot\frac{\varepsilon}{2}=\log\frac2\varepsilon+O(\varepsilon^2)$.
The remaining integral $-2r\int t^{2r-1}g(t)\,dt$ converges absolutely.
\end{proof}

\begin{remark}
The function $g$ is positive and integrable on $[0,\frac{\pi}{2})$, and
$\int_0^{\pi/2}g(t)\,dt=2G$, where $G$ is Catalan's constant. Thus $C_r$ is, up to the factor
$-2r$, the $(2r-1)$-st moment of $g$ on $[0,\frac{\pi}{2}]$. The exponential generating function
\[
  \sum_{r\ge1}C_r\frac{x^{2r}}{(2r)!}
  =\int_0^{\pi/2}\Bigl(\cosh(xt)-\cosh\bigl(\tfrac{\pi x}{2}\bigr)\Bigr)\sec t\,dt
\]
is an entire function of $x$.
\end{remark}

\subsection{From $C_r$ to odd zeta values}

\begin{theorem}\label{thm:convolution}
For $n\ge1$,
\[
  I_n=\int_0^{\pi/2}P_{2n}(t)\sec t\,dt=\sum_{r=1}^{n}(-1)^r\frac{\beta(2n+1-2r)}{(2r)!}\,C_r,
\]
and consequently
\begin{align*}
  \zeta(2n+1)&=\frac{1}{1-2^{-(2n+1)}}\cdot\frac{2}{\pi}
  \sum_{r=1}^{n}(-1)^r\frac{\beta(2n+1-2r)}{(2r)!}\,C_r\\
  &=\frac{1}{1-2^{-(2n+1)}}\cdot\frac{2}{\pi}
  \sum_{r=1}^{n}(-1)^{r-1}\frac{\beta(2n+1-2r)}{(2r-1)!}\int_0^{\pi/2}t^{2r-1}g(t)\,dt .
\end{align*}
\end{theorem}

\begin{proof}
Since $P_{2n}(\frac{\pi}{2})=0$ (Lemma~\ref{lem:P-fourier}),
\[
  P_{2n}(t)=P_{2n}(t)-P_{2n}\bigl(\tfrac{\pi}{2}\bigr)
  =\sum_{r=1}^{n}(-1)^r\frac{\beta(2n+1-2r)}{(2r)!}
   \Bigl(t^{2r}-\Bigl(\frac{\pi}{2}\Bigr)^{2r}\Bigr),
\]
the term $r=0$ cancelling. Multiplying by $\sec t$ and integrating each bounded term gives
the first identity; the others follow from Theorem~\ref{thm:intrep} and
Proposition~\ref{prop:Cr-mellin}.
\end{proof}

Since the coefficient of $C_n$ is $(-1)^n\beta(1)/(2n)!=(-1)^n\pi/(4\,(2n)!)\neq0$, the identity
can be solved recursively for $C_n$:
\begin{equation}\label{eq:Cr-recursion}
  C_n=(-1)^n\frac{4\,(2n)!}{\pi}\Bigl(\frac{\pi}{2}\lambda(2n+1)
      -\sum_{r=1}^{n-1}(-1)^r\frac{\beta(2n+1-2r)}{(2r)!}C_r\Bigr).
\end{equation}

\subsection{From odd zeta values to $C_r$}

\begin{lemma}\label{lem:g-fourier}
For $|t|<\frac{\pi}{2}$,
\[
  g(t)=2\sum_{k\ge0}(-1)^k\frac{\sin((2k+1)t)}{2k+1},
\]
and the series converges to $g$ in $L^2(0,\frac{\pi}{2})$.
\end{lemma}

\begin{proof}
For $|z|\le1$, $z\ne\pm1$, $\sum_{k\ge0}z^{2k+1}/(2k+1)=\artanh z$, the series converging on
the unit circle by Dirichlet's test and to this value by Abel's theorem. Take
$z=ie^{it}$; for $|t|<\frac{\pi}{2}$ we have $z^2\neq1$. The real part of the series is
$-\sum_k(-1)^k\sin((2k+1)t)/(2k+1)$, while
\[
  \Re\artanh(ie^{it})=\frac14\log\frac{|1+ie^{it}|^2}{|1-ie^{it}|^2}
  =\frac14\log\frac{1-\sin t}{1+\sin t}=-\frac12\artanh(\sin t)=-\frac12g(t),
\]
since $\frac{1+\sin t}{1-\sin t}=(\sec t+\tan t)^2$. The functions $\sin((2k+1)t)$ are
orthogonal on $[0,\frac{\pi}{2}]$ and the coefficients are square-summable, so the series also
converges in $L^2(0,\frac{\pi}{2})$, necessarily to its pointwise limit $g$.
\end{proof}

\begin{theorem}\label{thm:Cr-inverse}
For $r\ge1$,
\[
  C_r=-4r\sum_{j=1}^{r}(-1)^{j+1}\frac{(2r-1)!}{(2r-2j)!}
      \Bigl(\frac{\pi}{2}\Bigr)^{2r-2j}\lambda(2j+1).
\]
In particular $C_r$ is a $\Q[\pi^2]$-linear combination of $\zeta(3),\dots,\zeta(2r+1)$, in
which the coefficient of $\zeta(2r+1)$ is $(-1)^r\,4r\,(2r-1)!\,(1-2^{-2r-1})\neq0$.
\end{theorem}

\begin{proof}
Put $N=2r-1$. Since $t^{N}\in L^2(0,\frac{\pi}{2})$, Lemma~\ref{lem:g-fourier} gives
\[
  \int_0^{\pi/2}t^{N}g(t)\,dt=2\sum_{k\ge0}\frac{(-1)^k}{2k+1}J(2k+1),\qquad
  J(n)=\int_0^{\pi/2}t^{N}\sin(nt)\,dt .
\]
Repeated integration by parts gives the antiderivative
$\int t^{N}\sin(nt)\,dt=-\sum_{i=0}^{N}\frac{N!}{(N-i)!}\frac{t^{N-i}\cos(nt+i\frac{\pi}{2})}{n^{i+1}}$.
At $t=0$ only the term $i=N$ survives, and it vanishes because $N$ is odd. At
$t=\frac{\pi}{2}$, with $n=2k+1$, the cosine becomes
$\cos\bigl((k+\frac{i+1}{2})\pi\bigr)$, which is $0$ for even $i$ and $(-1)^{k+(i+1)/2}$ for odd
$i$. Writing $i=2j-1$ with $1\le j\le r$, we obtain
\[
  J(2k+1)=\sum_{j=1}^{r}(-1)^{k+j+1}\frac{N!}{(2r-2j)!}\Bigl(\frac{\pi}{2}\Bigr)^{2r-2j}
          \frac{1}{(2k+1)^{2j}} .
\]
After substitution, the signs $(-1)^k$ cancel and the sum over $k$ of $(2k+1)^{-2j-1}$ equals
$\lambda(2j+1)$. Multiplying by $-2r$ and using Proposition~\ref{prop:Cr-mellin} gives the
formula. The coefficient of $\lambda(2r+1)$ is $-4r(-1)^{r+1}(2r-1)!$, which gives the last
assertion.
\end{proof}

\begin{corollary}\label{cor:Cr-small}
\begin{align*}
  C_1&=-\tfrac72\zeta(3),\\
  C_2&=-\tfrac{21\pi^2}{4}\zeta(3)+\tfrac{93}{2}\zeta(5),\\
  C_3&=-\tfrac{105\pi^4}{32}\zeta(3)+\tfrac{1395\pi^2}{8}\zeta(5)-\tfrac{5715}{4}\zeta(7).
\end{align*}
Equivalently,
\[
  \zeta(3)=-\tfrac27C_1,\qquad
  \zeta(5)=\tfrac{7\pi^2}{62}\zeta(3)+\tfrac{2}{93}C_2,\qquad
  \zeta(7)=\tfrac{31\pi^2}{254}\zeta(5)-\tfrac{7\pi^4}{3048}\zeta(3)-\tfrac{4}{5715}C_3 .
\]
\end{corollary}

\begin{proof}
Apply Theorem~\ref{thm:Cr-inverse} with $r=1,2,3$ and
$\lambda(3)=\frac78\zeta(3)$, $\lambda(5)=\frac{31}{32}\zeta(5)$, $\lambda(7)=\frac{127}{128}\zeta(7)$,
and solve for the highest zeta value.
\end{proof}

\begin{corollary}\label{cor:module}
For every $R\ge1$,
\[
  \sum_{r=1}^{R}\Q[\pi^2]\,C_r=\sum_{j=1}^{R}\Q[\pi^2]\,\zeta(2j+1).
\]
In particular $\Q(\pi,C_1,\dots,C_R)=\Q(\pi,\zeta(3),\dots,\zeta(2R+1))$, and if $C_r$ is
algebraic over $\Q(\pi)$, then $\zeta(2r+1)$ is algebraic over
$\Q(\pi,\zeta(3),\dots,\zeta(2r-1))$.
\end{corollary}

\begin{proof}
By Theorem~\ref{thm:Cr-inverse}, the transition matrix from
$(\zeta(3),\dots,\zeta(2R+1))$ to $(C_1,\dots,C_R)$ is triangular over $\Q[\pi^2]$ with
nonzero rational diagonal entries, so it is invertible over $\Q[\pi^2]$.
\end{proof}

\begin{remark}
Corollary~\ref{cor:module} shows that the $C_r$ are not new transcendental constants: they
are a change of coordinates, adapted to the secant kernel, for the odd zeta values over
$\Q[\pi^2]$. Their usefulness lies in the Mellin form of
Proposition~\ref{prop:Cr-mellin}, which leads to the mean value points of
Section~\ref{sec:gd}, and in the rapidly convergent series below.
\end{remark}

\begin{remark}[The role of $\pi$]\label{rem:role-of-pi}
The transition coefficients in Theorem~\ref{thm:Cr-inverse} involve $\pi^2$, so the two
families generate the same field only after $\pi$ is adjoined. With $\pi$ included they carry
the same algebraic information. Indeed, since the families
\[
  \pi,C_1,\dots,C_R\qquad\text{and}\qquad \pi,\zeta(3),\dots,\zeta(2R+1)
\]
both generate the field
$\Q(\pi,C_1,\dots,C_R)=\Q(\pi,\zeta(3),\dots,\zeta(2R+1))$ of Corollary~\ref{cor:module}, one
of these families of $R+1$ numbers is algebraically independent if and only if the other is.
The same holds over $\Q(\pi)$: $C_1,\dots,C_R$ are algebraically independent over $\Q(\pi)$ if
and only if $\zeta(3),\dots,\zeta(2R+1)$ are. Without $\pi$, however, the algebraic
independence of $C_1,\dots,C_R$ over $\Q$ does not formally imply that of
$\zeta(3),\dots,\zeta(2R+1)$. It only gives
$\operatorname{trdeg}_{\Q}\Q(\pi^2,C_1,\dots,C_R)\ge R$, which leaves room for one algebraic
relation among the odd zeta values to be absorbed by the powers of $\pi^2$ in the
off-diagonal terms. (For $R=1$ there is no difference, since $C_1=-\frac72\zeta(3)$.) Both
forms of the statement are open unconditionally; both follow from Conjecture~\ref{conj:period},
and hence from the claimed result \cite{OAIzeta}; see
Proposition~\ref{prop:period-Cr}.
\end{remark}

\subsection{Series representations}

\begin{theorem}\label{thm:beta-series}
For $r\ge1$,
\begin{align}
  C_r&=\frac{\pi^{2r}}{2^{2r-1}}\sum_{m\ge0}
       \Bigl(\frac{1}{2r+2m+1}-\frac{1}{2m+1}\Bigr)\beta(2m+1)\label{eq:Cr-beta}\\
     &=\frac{\pi^{2r}}{2^{2r-1}}\sum_{m\ge0}
       \Bigl(\frac{1}{2r+2m+1}-\frac{1}{2m+1}\Bigr)\frac{|E_{2m}|}{4^{m+1}(2m)!}\pi^{2m+1}
       \label{eq:Cr-pi}\\
     &=-2\Bigl(\frac{\pi}{2}\Bigr)^{2r}\sum_{k=0}^{r-1}\frac{1}{2k+1}
       -\frac{r\,\pi^{2r}}{2^{2r-2}}\sum_{m\ge0}\frac{\beta(2m+1)-1}{(2m+1)(2m+2r+1)} .
       \label{eq:Cr-fast}
\end{align}
The terms of the last series are bounded by $3^{-2m-1}/((2m+1)(2m+2r+1))$.
\end{theorem}

\begin{proof}
On $[0,\frac{\pi}{2})$, $\sec t=\sum_m\frac{|E_{2m}|}{(2m)!}t^{2m}$ with nonnegative coefficients,
and $t^{2r}-(\frac{\pi}{2})^{2r}\le0$. Hence every term of
$\bigl(t^{2r}-(\frac{\pi}{2})^{2r}\bigr)\sum_m\frac{|E_{2m}|}{(2m)!}t^{2m}$ is nonpositive, and
termwise integration is justified by monotone convergence:
\[
  C_r=\sum_{m\ge0}\frac{|E_{2m}|}{(2m)!}\int_0^{\pi/2}\Bigl(t^{2r+2m}-\Bigl(\frac{\pi}{2}\Bigr)^{2r}t^{2m}\Bigr)dt
     =\sum_{m\ge0}\frac{|E_{2m}|}{(2m)!}\Bigl(\frac{\pi}{2}\Bigr)^{2r+2m+1}
      \Bigl(\frac{1}{2r+2m+1}-\frac{1}{2m+1}\Bigr).
\]
By \eqref{eq:euler-beta}, $\frac{|E_{2m}|}{(2m)!}(\frac{\pi}{2})^{2m+1}=2\beta(2m+1)$, which gives
\eqref{eq:Cr-beta}, and \eqref{eq:beta-odd} gives \eqref{eq:Cr-pi}. For \eqref{eq:Cr-fast},
write $\beta(2m+1)=1+(\beta(2m+1)-1)$. The series
$\sum_{m\ge0}\bigl(\frac{1}{2m+2r+1}-\frac{1}{2m+1}\bigr)$ telescopes to
$-\sum_{k=0}^{r-1}\frac{1}{2k+1}$, and
$\frac{1}{2m+2r+1}-\frac{1}{2m+1}=\frac{-2r}{(2m+1)(2m+2r+1)}$. The bound on the terms follows
from $0\le1-\beta(2m+1)\le3^{-2m-1}$.
\end{proof}

\begin{remark}
The series \eqref{eq:Cr-beta} converges slowly, with terms of order $m^{-2}$, while
\eqref{eq:Cr-fast} gains a factor $\frac19$ per term; twenty terms give more than twenty
correct digits. Formula \eqref{eq:Cr-pi} exhibits $C_r$ as a power series in $\pi$ with rational
coefficients, convergent because $|E_{2m}|/(2m)!\sim2(2/\pi)^{2m+1}$. The finite sum
in \eqref{eq:Cr-fast} is related to the digamma function by
$\sum_{k=0}^{r-1}\frac{1}{2k+1}=H_{2r}-\frac12H_r=\frac12\psi(r+\frac12)+\log2+\frac{\gamma}{2}$.
\end{remark}

\begin{remark}[Integer linear forms from the secant kernel]\label{rem:linear-forms}
Put $\mu_j=(\frac{2}{\pi})^{2j}\lambda(2j+1)$ for $j\ge1$. Let $q\in\Z[x]$ be even with
$q(1)=0$. Then
\begin{equation}\label{eq:linear-forms}
  \frac{\pi}{2}\int_0^1 q(x)\sec\frac{\pi x}{2}\,dx
  =2\sum_{j\ge1}(-1)^j\,q^{(2j)}(1)\,\mu_j ,
\end{equation}
a linear form with integer coefficients in $\zeta(3)/\pi^2,\zeta(5)/\pi^4,\dots$ (up to the
factors $1-2^{-2j-1}$ in $\lambda$). Indeed, write $q=\sum_{r\ge1}c_r(x^{2r}-1)$ with
$c_r\in\Z$. The substitution $t=\frac{\pi}{2}x$ gives
$\frac{\pi}{2}\int_0^1(x^{2r}-1)\sec\frac{\pi x}{2}\,dx=(\frac{2}{\pi})^{2r}C_r$, and
Theorem~\ref{thm:Cr-inverse} gives
$(\frac{2}{\pi})^{2r}C_r=-2\sum_{j=1}^{r}(-1)^{j+1}\frac{(2r)!}{(2r-2j)!}\mu_j$; finally
$\sum_r c_r\frac{(2r)!}{(2r-2j)!}=q^{(2j)}(1)$ for $j\ge1$. The case $q=x^{2r}-1$ is
Theorem~\ref{thm:Cr-inverse} itself.

The function $(1-x^2)\sec\frac{\pi x}{2}$ is even and extends analytically to $\C$ except for
poles at $x=\pm3,\pm5,\dots$. Taking $q_m(x)=(1-x^2)\,4^mP_{2m}(x)$, where $P_{2m}$ is the Legendre
polynomial (so $4^mP_{2m}\in\Z[x]$), the classical estimate for Legendre coefficients of a
function analytic inside the ellipse with foci $\pm1$ passing through $\pm3$ shows that the
left side of \eqref{eq:linear-forms} decays like
$\bigl(4(\sqrt2-1)^4\bigr)^m\approx0.118^m$; here $(\sqrt2-1)^4=17-12\sqrt2$ is the same
number that governs Ap\'ery's approximations to $\zeta(3)$. Numerically:
\begin{center}
\begin{tabular}{cccc}
  $m$ & value of \eqref{eq:linear-forms} & $\log_{10}\max_j|2q_m^{(2j)}(1)|$ & forms in \\ \hline
  $2$ & $2.6\times10^{-2}$ & $5.0$ & $\mu_1,\mu_2,\mu_3$\\
  $4$ & $3.1\times10^{-4}$ & $11.0$ & $\mu_1,\dots,\mu_5$\\
  $8$ & $4.5\times10^{-8}$ & $24.9$ & $\mu_1,\dots,\mu_9$
\end{tabular}
\end{center}
These forms do not lead to an irrationality statement, for two reasons. First, $q_m$ has
degree $2m+2$, so the form involves $\mu_1,\dots,\mu_{m+1}$: the number of constants grows with
$m$, whereas irrationality and linear independence criteria (Ap\'ery \cite{Apery}, Nesterenko \cite{Nesterenko}) need
forms in a fixed set of numbers including $1$. This cannot be repaired within
\eqref{eq:linear-forms}: an even polynomial $q$ with all even-order derivatives at $1$ equal
to $0$ satisfies $q(1+h)=-q(1-h)=-q(h-1)$, hence $q(x+2)=-q(x)$ and $q=0$; consequently, for
fixed $J$ the even $q$ of any degree with $q(1)=0$ and $q^{(2j)}(1)=0$ for all $j>J$ form a
space of dimension at most $J$, and no infinite sequence of forms in $\mu_1,\dots,\mu_J$ arises.
Second, the coefficients grow roughly like $10^{3.5m}$, much faster than the forms decay.
\end{remark}

\begin{example}
Numerically,
\[
  C_1=-4.2071991611,\qquad C_2=-14.0679464202,\qquad C_3=-40.3193737066;
\]
see
Table~\ref{tab:numerics}. These agree with Theorem~\ref{thm:Cr-inverse},
Proposition~\ref{prop:Cr-mellin} and \eqref{eq:Cr-fast} to the precision of the computation.
\end{example}

\subsection{Consecutive constants}\label{subsec:consecutive}

Throughout this subsection put
\[
  O_r=\sum_{k=0}^{r-1}\frac{1}{2k+1},\qquad
  \Lambda_r=-\Bigl(\frac{2}{\pi}\Bigr)^{2r}C_r>0 ,
\]
so that $\Lambda_r$ is the quantity of Definition~\ref{def:xi}. The series of
Theorem~\ref{thm:beta-series} relate consecutive constants $C_r$ and $C_{r+1}$ in three ways:
by an exact difference formula, by an exact closed form for the divergent part of
\eqref{eq:Cr-beta}, and by two-sided bounds for the ratio $C_{r+1}/C_r$.

\begin{proposition}[Consecutive differences]\label{prop:Cr-diff}
For $r\ge1$,
\[
  C_{r+1}-\frac{\pi^2}{4}\,C_r=-K_r,\qquad
  K_r=\int_0^{\pi/2}t^{2r}\Bigl(\frac{\pi^2}{4}-t^2\Bigr)\sec t\,dt
     =\frac{\pi^{2r+2}}{2^{2r}}\sum_{m\ge0}\frac{\beta(2m+1)}{(2m+2r+1)(2m+2r+3)} .
\]
In particular $K_r>0$, and equivalently
$\Lambda_{r+1}-\Lambda_r=(\frac{2}{\pi})^{2r+2}K_r>0$.
\end{proposition}

\begin{proof}
For the integral, note that
$\bigl(t^{2r+2}-(\frac{\pi}{2})^{2r+2}\bigr)-\frac{\pi^2}{4}\bigl(t^{2r}-(\frac{\pi}{2})^{2r}\bigr)
=-t^{2r}\bigl(\frac{\pi^2}{4}-t^2\bigr)$. The integrand of $K_r$ is positive on $(0,\frac{\pi}{2})$
and bounded, since $\frac{\pi}{2}-t$ cancels the pole of $\sec t$ at $\frac{\pi}{2}$. For the
series, \eqref{eq:Cr-beta} gives
$C_{r+1}=\frac{\pi^{2r+2}}{2^{2r+1}}\sum_m d_{r+1}(m)\beta(2m+1)$ and
$\frac{\pi^2}{4}C_r=\frac{\pi^{2r+2}}{2^{2r+1}}\sum_m d_r(m)\beta(2m+1)$, where
$d_r(m)=\frac{1}{2r+2m+1}-\frac{1}{2m+1}$. Both series converge, so they may be subtracted
term by term. The divergent part $-\frac{1}{2m+1}$ cancels, and
$d_{r+1}(m)-d_r(m)=\frac{1}{2m+2r+3}-\frac{1}{2m+2r+1}=\frac{-2}{(2m+2r+1)(2m+2r+3)}$.
\end{proof}

Thus $\frac{\pi^2}{4}$ is the natural multiplier linking consecutive constants. By
Proposition~\ref{prop:Cr-diff}, the sequence $\Lambda_r$ is strictly increasing, and hence so is
$\xi_r=\gd(\Lambda_r)$.

\begin{lemma}\label{lem:beta-tail-sums}
\[
  \sum_{m\ge0}\frac{1-\beta(2m+1)}{2m+1}=\frac12\log\frac{\pi}{2},\qquad
  \sum_{m\ge0}\bigl(1-\beta(2m+1)\bigr)=\frac14 .
\]
\end{lemma}

\begin{proof}
For $s\ge1$, grouping the terms of $\beta(s)$ in pairs gives
$1-\beta(s)=\sum_{j\ge1}\bigl((4j-1)^{-s}-(4j+1)^{-s}\bigr)$, a series of positive terms. Hence
the double series below have nonnegative terms, and the order of summation may be
interchanged. With $\sum_{m\ge0}\frac{x^{2m+1}}{2m+1}=\artanh x=\frac12\log\frac{1+x}{1-x}$,
\[
  \sum_{m\ge0}\frac{1-\beta(2m+1)}{2m+1}
  =\sum_{j\ge1}\Bigl(\artanh\frac{1}{4j-1}-\artanh\frac{1}{4j+1}\Bigr)
  =\frac12\sum_{j\ge1}\log\frac{(2j)^2}{(2j-1)(2j+1)}=\frac12\log\frac{\pi}{2},
\]
by the Wallis product $\prod_{j\ge1}\frac{(2j)^2}{(2j-1)(2j+1)}=\frac{\pi}{2}$. Similarly, with
$\sum_{m\ge0}x^{2m+1}=\frac{x}{1-x^2}$ and $\frac{x}{1-x^2}=\frac14\bigl(\frac1k+\frac1{k+1}\bigr)$
for $x=\frac{1}{2k+1}$,
\[
  \sum_{m\ge0}\bigl(1-\beta(2m+1)\bigr)
  =\frac14\sum_{j\ge1}\Bigl(\frac{1}{2j-1}+\frac{1}{2j}-\frac{1}{2j}-\frac{1}{2j+1}\Bigr)
  =\frac14 . \qedhere
\]
\end{proof}

\begin{theorem}[Exact form of the divergent part]\label{thm:Cr-wallis}
For $r\ge1$,
\[
  C_r=-2\Bigl(\frac{\pi}{2}\Bigr)^{2r}\Bigl[\,O_r-\frac12\log\frac{\pi}{2}+R_r\Bigr],
  \qquad
  R_r=\sum_{m\ge0}\frac{1-\beta(2m+1)}{2m+2r+1},
\]
that is, $\Lambda_r=2O_r-\log\frac{\pi}{2}+2R_r$. Moreover $0<R_r<\frac{1}{8r}$ and
$R_r=\frac{1}{8r}+O(r^{-2})$. Consequently
\[
  2O_r-\log\frac{\pi}{2}<\Lambda_r<2O_r-\log\frac{\pi}{2}+\frac{1}{4r}.
\]
\end{theorem}

\begin{proof}
Since $\frac{r\pi^{2r}}{2^{2r-2}}=4r(\frac{\pi}{2})^{2r}$ and
$\frac{2r}{(2m+1)(2m+2r+1)}=\frac{1}{2m+1}-\frac{1}{2m+2r+1}$, formula \eqref{eq:Cr-fast} reads
\[
  C_r=-2\Bigl(\frac{\pi}{2}\Bigr)^{2r}\Bigl[\,O_r-\sum_{m\ge0}\bigl(1-\beta(2m+1)\bigr)
      \Bigl(\frac{1}{2m+1}-\frac{1}{2m+2r+1}\Bigr)\Bigr].
\]
Both parts of the last series converge (the terms are $O(3^{-2m})$), and the first part equals
$\frac12\log\frac{\pi}{2}$ by Lemma~\ref{lem:beta-tail-sums}. This gives the formula. All terms
of $R_r$ are positive. Writing
$\frac{1}{2m+2r+1}=\frac{1}{2r}-\frac{2m+1}{2r(2m+2r+1)}$ and using
Lemma~\ref{lem:beta-tail-sums}, we get
\[
  R_r=\frac{1}{8r}-\frac{1}{2r}\sum_{m\ge0}\bigl(1-\beta(2m+1)\bigr)\frac{2m+1}{2m+2r+1},
\]
where the last sum is positive and at most
$\frac{1}{2r}\sum_m(2m+1)3^{-2m-1}=O(r^{-1})$, because $0<1-\beta(2m+1)\le3^{-2m-1}$. Hence
$0<R_r<\frac{1}{8r}$ and $R_r=\frac{1}{8r}+O(r^{-2})$.
\end{proof}

\begin{remark}
Since $2O_r=2H_{2r}-H_r$, Theorem~\ref{thm:Cr-wallis} is consistent with
Proposition~\ref{prop:xi-asymp}: the two expressions for $\Lambda_r$ differ by
$H_{2r}-H_r-\log2+2R_r=-\frac{1}{4r}+\frac{1}{4r}+O(r^{-2})$. Proposition~\ref{prop:xi-asymp}
gives the sharper asymptotic expansion. Theorem~\ref{thm:Cr-wallis} instead gives an exact
decomposition in which the divergent part of \eqref{eq:Cr-beta} is evaluated in closed form. The
transcendental constant $\frac12\log\frac{\pi}{2}$, coming from the Wallis product, is separated
from a remainder $R_r$ with positive terms that decay like $3^{-2m}$. For $r=1$, with
$C_1=-\frac72\zeta(3)$, it reads
\[
  \frac{7\zeta(3)}{\pi^2}=1-\frac12\log\frac{\pi}{2}+\sum_{m\ge0}\frac{1-\beta(2m+1)}{2m+3}.
\]
\end{remark}

\begin{corollary}[The ratio of consecutive constants]\label{cor:Cr-ratio}
For $r\ge1$,
\[
  \frac{2}{2r+1}-\frac{1}{(2r+1)(2r+3)}<\Lambda_{r+1}-\Lambda_r<\frac{2}{2r+1},
\]
and
\[
  \frac{\pi^2}{4}<\frac{C_{r+1}}{C_r}
  <\frac{\pi^2}{4}\Bigl(1+\frac{1}{(2r+1)\bigl(O_r-\frac12\log\frac{\pi}{2}\bigr)}\Bigr).
\]
In particular $C_{r+1}/C_r$ decreases to $\frac{\pi^2}{4}$, with
$\frac{C_{r+1}}{C_r}-\frac{\pi^2}{4}\sim\frac{\pi^2}{4\,r\log r}$.
\end{corollary}

\begin{proof}
By Theorem~\ref{thm:Cr-wallis},
$\Lambda_{r+1}-\Lambda_r=\frac{2}{2r+1}-2(R_r-R_{r+1})$, and
\[
  R_r-R_{r+1}=\sum_{m\ge0}\bigl(1-\beta(2m+1)\bigr)\frac{2}{(2m+2r+1)(2m+2r+3)} .
\]
This is positive, and by Lemma~\ref{lem:beta-tail-sums} it is less than
$\frac{2}{(2r+1)(2r+3)}\cdot\frac14$. This gives the first pair of inequalities. Next,
$\frac{C_{r+1}}{C_r}=\frac{\pi^2}{4}\cdot\frac{\Lambda_{r+1}}{\Lambda_r}
=\frac{\pi^2}{4}\bigl(1+\frac{\Lambda_{r+1}-\Lambda_r}{\Lambda_r}\bigr)$. The lower bound follows
from $\Lambda_{r+1}>\Lambda_r$. The upper bound follows from $\Lambda_{r+1}-\Lambda_r<\frac{2}{2r+1}$
and $\Lambda_r>2O_r-\log\frac{\pi}{2}>0$ (note $O_r\ge1>\frac12\log\frac{\pi}{2}$). Finally
$\Lambda_r\sim\log r$ by Theorem~\ref{thm:Cr-wallis}, and $\Lambda_{r+1}-\Lambda_r\sim\frac1r$.
For monotonicity, the first pair of inequalities gives
$\Lambda_{r+2}-\Lambda_{r+1}<\frac{2}{2r+3}<\frac{4r+5}{(2r+1)(2r+3)}<\Lambda_{r+1}-\Lambda_r$, so the
differences decrease. Since $\Lambda_{r+1}/\Lambda_r=1+(\Lambda_{r+1}-\Lambda_r)/\Lambda_r$, where the
numerator decreases and the denominator increases, the ratio decreases.
\end{proof}

\begin{remark}
The bounds are tight. For $r=1$, $\Lambda_2-\Lambda_1=0.60563$ lies in $(0.6,0.\overline{6})$. For
$r=80$, $C_{81}/C_{80}-\frac{\pi^2}{4}=0.0051818$, compared with the upper bound $0.0052004$.
Corollary~\ref{cor:Cr-ratio} locates $C_{r+1}/C_r$ in an explicit interval. It says nothing about
the arithmetic of the ratio. By Corollary~\ref{cor:module}, a relation $aC_r+bC_{r+1}=0$ with
$a,b\in\Q(\pi)$ not both zero forces $b\ne0$, and hence places $\zeta(2r+3)$ in the
$\Q(\pi)$-span of $\zeta(3),\dots,\zeta(2r+1)$. Thus the $\Q(\pi)$-linear independence of $C_r$
and $C_{r+1}$ follows from that of $\zeta(3),\dots,\zeta(2r+3)$, which is open already for
$r=1$. Likewise $C_2/C_1=\frac32\pi^2-\frac{93}{7}\zeta(5)/\zeta(3)$, whose irrationality is open.
Both statements follow from the claimed result \cite{OAIzeta}: a rational value of $C_2/C_1$
would be a nontrivial polynomial relation among $\pi$, $\zeta(3)$ and $\zeta(5)$.
\end{remark}

%% file: sec6_nonelem.tex
\section{Non-elementarity of the antiderivatives}\label{sec:nonelem}

The definite integrals $I_n$ and $C_r$ are explicit in terms of zeta values, but the
corresponding indefinite integrals are not elementary. We prove this with Liouville's
theorem on integration in finite terms and a residue computation of the kind used in the
Risch algorithm \cite{Risch,Rosenlicht,Bronstein}.

\subsection{Setting}
Let $F=\C(t)$ with the derivation $\frac{d}{dt}$, and let $K=F(\theta)$ with $\theta=e^{it}$,
so $\theta'=i\theta$. The element $\theta$ is transcendental over $F$ and the field of
constants of $K$ is $\C$. In $K$,
\begin{equation}\label{eq:sec-theta}
  \sec t=\frac{2\theta}{\theta^2+1}=\frac{1}{\theta-i}+\frac{1}{\theta+i},
\end{equation}
so every function $Q(t)\sec t$ with $Q\in\C[t]$ lies in $K$.

\begin{theorem}[Liouville; see \cite{Rosenlicht}]\label{thm:liouville}
Let $K$ be a differential field of characteristic zero with algebraically closed field of
constants $\C$, and let $f\in K$. If $f$ has an antiderivative in some elementary extension
of $K$ with the same constants, then there are $v_0,v_1,\dots,v_N\in K$ and
$c_1,\dots,c_N\in\C$ such that
\[
  f=v_0'+\sum_{j=1}^{N}c_j\frac{v_j'}{v_j}.
\]
\end{theorem}

\subsection{A residue at $\theta=i$}
Let $p=\theta-i\in F[\theta]$. It is irreducible, and it does not divide its derivative
$p'=i\theta$. For $0\ne v\in K$ let $\nu_p(v)\in\Z$ be the order of $v$ at $p$, and for $v$ with
$\nu_p(v)\ge-1$ define the residue
\[
  \operatorname{Res}_p(v)=(pv)\big|_{\theta=i}\in F .
\]

\begin{lemma}\label{lem:orders}
Let $0\ne v\in K$.
\begin{enumerate}
  \item If $\nu_p(v)\ge0$, then $\nu_p(v')\ge0$.
  \item If $\nu_p(v)=-e<0$, then $\nu_p(v')=-e-1$.
  \item $\nu_p(v'/v)\ge-1$ and $\operatorname{Res}_p(v'/v)=-\nu_p(v)$; in particular the residue
        is an integer.
\end{enumerate}
\end{lemma}

\begin{proof}
(1) Write $v=b/c$ with $b,c\in F[\theta]$ and $p\nmid c$. Since the derivation maps
$F[\theta]$ into itself, $v'=(b'c-bc')/c^2$ has no pole at $p$.

(2) Write $v=a/p^{e}$ with $\nu_p(a)=0$. Then $v'=a'/p^{e}-e\,a\,p'/p^{e+1}$. The first term has
order at least $-e$ by (1), and the second has order exactly $-e-1$ because $p\nmid a$ and
$p\nmid p'$.

(3) Write $v=p^{e}w$ with $e=\nu_p(v)$ and $\nu_p(w)=0$. Then $v'/v=e\,p'/p+w'/w$, where $w'/w$ has
no pole at $p$ by (1). Hence $\operatorname{Res}_p(v'/v)=e\,p'|_{\theta=i}=e\cdot i\cdot i=-e$.
\end{proof}

\subsection{The theorem}

\begin{theorem}\label{thm:nonelem}
Let $Q\in\C[t]$. The function $Q(t)\sec t$ has an elementary antiderivative if and only if
$Q$ is constant.
\end{theorem}

\begin{proof}
If $Q=c$ is constant, $c\log(\sec t+\tan t)$ is an antiderivative. Conversely, suppose
$f=Q(t)\sec t$ has an elementary antiderivative, and write $f$ as in
Theorem~\ref{thm:liouville}. By \eqref{eq:sec-theta}, $\nu_p(f)\ge-1$ and
$\operatorname{Res}_p(f)=Q(t)$, since $1/(\theta+i)$ is regular at $\theta=i$. If $v_0$ had a pole
at $p$, then by Lemma~\ref{lem:orders}(2) $v_0'$ would have a pole of order at least $2$ at
$p$, which no other term could cancel: $f$ and the logarithmic derivatives have order at
least $-1$ there. Hence $\nu_p(v_0)\ge0$ and $\nu_p(v_0')\ge0$ by Lemma~\ref{lem:orders}(1).
Taking residues at $p$ and using Lemma~\ref{lem:orders}(3), we obtain
\[
  Q(t)=\operatorname{Res}_p(f)=\sum_{j=1}^{N}c_j\operatorname{Res}_p\Bigl(\frac{v_j'}{v_j}\Bigr)
      =-\sum_{j=1}^{N}c_j\,\nu_p(v_j)\in\C .
\]
Thus $Q$ is constant.
\end{proof}

\begin{corollary}\label{cor:nonelem}
For $n\ge1$ and $r\ge1$, the indefinite integrals
\[
  \int P_{2n}(t)\sec t\,dt,\qquad \int\Bigl(t^{2r}-\Bigl(\frac{\pi}{2}\Bigr)^{2r}\Bigr)\sec t\,dt,
  \qquad \int t^{2r-1}\log(\sec t+\tan t)\,dt
\]
are not elementary.
\end{corollary}

\begin{proof}
The first two follow from Theorem~\ref{thm:nonelem}, because $P_{2n}$ has degree $2n\ge2$. For
the third, integration by parts gives
$\int t^{2r}\sec t\,dt=t^{2r}g(t)-2r\int t^{2r-1}g(t)\,dt$, where $g(t)=\log(\sec t+\tan t)$ is
elementary. If $\int t^{2r-1}g$ were elementary, then $\int t^{2r}\sec t$ would be elementary too,
contradicting Theorem~\ref{thm:nonelem}.
\end{proof}

\begin{remark}
Non-elementarity of the antiderivative does not prevent the definite integral from having
a closed form: $\int_0^{\pi/2}P_{2n}(t)\sec t\,dt=\frac{\pi}{2}\lambda(2n+1)$. The antiderivatives
can be written with polylogarithms of $\pm ie^{it}$, the standard functions that arise when
integrating $t^k/(\theta\mp i)$ in the exponential extension; Theorem~\ref{thm:nonelem} shows
that the polylogarithms cannot all cancel.
\end{remark}

%% file: sec8_gd.tex
\section{Mean value points and the arithmetic of Gudermann pairs}\label{sec:gd}

As before, $g=\gd^{-1}$. Recall (Definition~\ref{def:gd-pair}) that a Gudermann pair is
$(x,y)$ with $y>0$, $x=\gd(y)$ and $y=g(x)$, so $0<x<\frac{\pi}{2}$.

\subsection{Algebraic and transcendental values of $\gd$ and $\gd^{-1}$}

\begin{theorem}\label{thm:gd-x-alg}
If $(x,y)$ is a Gudermann pair, then $x$ and $y$ are not both algebraic.
\end{theorem}

\begin{proof}
Suppose both are algebraic. The numbers $ix$ and $2y$ are nonzero, one purely imaginary and
one real, hence linearly independent over $\Q$. By Lemma~\ref{lem:tools}(b), $u=e^{ix}$ and
$v=e^{2y}$ are algebraically independent over $\Qbar$, contradicting the nontrivial
relation \eqref{eq:gd-uv}.
\end{proof}

\begin{theorem}\label{thm:gd-alg}
Let $\mathcal A=\{x\in(0,\frac{\pi}{2}):g(x)\in\Qbar\}$ and $\mathcal B=\{y>0:\gd(y)\in\Qbar\}$.
Then $\mathcal A=\gd(\Qbar\cap(0,\infty))$ and $\mathcal B=g(\Qbar\cap(0,\frac{\pi}{2}))$. Both sets
are countable, $\mathcal A$ is dense in $(0,\frac{\pi}{2})$, $\mathcal B$ is dense in $(0,\infty)$, and
every element of $\mathcal A\cup\mathcal B$ is transcendental.
\end{theorem}

\begin{proof}
Since $\gd$ and $g$ are mutually inverse homeomorphisms between $(0,\infty)$ and
$(0,\frac{\pi}{2})$, the descriptions of $\mathcal A$ and $\mathcal B$ are immediate, and
homeomorphisms preserve countability and density. Transcendence of the elements follows
from Theorem~\ref{thm:gd-x-alg}.
\end{proof}

\begin{theorem}\label{thm:gd-trig-alg}
For a Gudermann pair $(x,y)$ the following are equivalent:
\begin{enumerate}
  \item[(i)] one of $\sin x$, $\cos x$, $\tan x$ is algebraic;
  \item[(ii)] $e^{ix}$ is algebraic;
  \item[(iii)] one of $e^{y}$, $\sinh y$, $\cosh y$, $\tanh y$ is algebraic.
\end{enumerate}
When they hold, both $x$ and $y$ are transcendental.
\end{theorem}

\begin{proof}
For $0<x<\frac{\pi}{2}$, each of $\sin x,\cos x,\tan x$ determines the others algebraically,
so (i) holds if and only if $\sin x$ and $\cos x$ are both algebraic, which is (ii). For $y>0$,
$e^{y}=\sinh y+\sqrt{1+\sinh^2y}=\cosh y+\sqrt{\cosh^2y-1}$ and
$e^{2y}=\frac{1+\tanh y}{1-\tanh y}$, so each condition in (iii) is equivalent to $e^{y}\in\Qbar$.
By \eqref{eq:gd-dictionary}, (i) and (iii) are equivalent. Under these conditions
$e^{ix}\ne1$ and $e^{y}\ne1$, so $ix$ and $y$ are transcendental by Lemma~\ref{lem:tools}(a).
\end{proof}

\begin{proposition}\label{prop:gd-pi}
Under the conditions of Theorem~\ref{thm:gd-trig-alg}, $x/\pi$ is either rational or
transcendental. It equals $q\in\Q\cap(0,\frac12)$ exactly when $y=\log(\sec q\pi+\tan q\pi)$.
\end{proposition}

\begin{proof}
If $x=\pi b$ with $b$ algebraic and irrational, then $e^{ix}=(-1)^{b}$ is transcendental by
Lemma~\ref{lem:tools}(c), contradicting (ii). The second assertion is \eqref{eq:gd-exp}.
\end{proof}

\begin{example}\label{ex:gd-pairs}
The following Gudermann pairs consist of transcendental numbers:
\[
\renewcommand{\arraystretch}{1.4}
\begin{array}{c|ccccc}
  x & \frac{\pi}{6} & \frac{\pi}{4} & \frac{\pi}{3} & \arcsin\frac35=\arctan\frac34 & \arctan\frac43\\ \hline
  y & \frac12\log3 & \log(1+\sqrt2) & \log(2+\sqrt3) & \log2 & \log3
\end{array}
\]
More generally, both coordinates are transcendental when $x=q\pi$ ($q\in\Q$), when $x$ is
$\arcsin$, $\arccos$ or $\arctan$ of an algebraic number, when $y=\log b$ with $b>1$ algebraic
(then $x=\arctan\frac{b-b^{-1}}{2}$), or when $y$ is $\operatorname{arsinh}$,
$\operatorname{arcosh}$ or $\artanh$ of an algebraic number.
\end{example}

\subsection{Intermediate and mean value points}\label{subsec:ivt}
The intermediate value theorem (IVT), Rolle's theorem, the Lagrange and Cauchy mean value
theorems (MVT), the integral mean value theorem and Taylor's theorem with Lagrange
remainder each produce a point $c\in(a,b)$ as a solution of an equation $\Phi(c)=\lambda$,
where $\Phi$ is $f$, $f'$, $f'/g'$ or $f^{(n+1)}$, and $\lambda$ is built from the data at the
endpoints. The arithmetic nature of $c$ therefore depends on two ingredients: the
arithmetic of $\lambda$, and which points of the graph of $\Phi$ can have algebraic
coordinates. Theorem~\ref{thm:gd-x-alg} is an instance of the second ingredient for
$\Phi=g$: the IVT point of $g$ at a nonzero algebraic level is transcendental.

To decide the nature of $c$ one needs, beyond the hypotheses of the classical theorem:
\begin{enumerate}
  \item[(H0)] \emph{determinacy}: $\Phi$ strictly monotone, so that $c$ is unique (otherwise
        statements concern every solution);
  \item[(H1)] \emph{arithmetic data}: algebraic endpoints and levels;
  \item[(H2)] \emph{an arithmetic class of functions}: algebraic functions (then every point
        is algebraic); exponential polynomials and $E$-functions
        (Lemma~\ref{lem:tools}(b) and the Siegel--Shidlovskii theorem in Beukers' form
        \cite{Beukers}); logarithms (Lemma~\ref{lem:tools}(d)); otherwise only conditional
        results are available;
  \item[(H3)] \emph{non-degeneracy}: no functional identity forces an algebraic solution;
        in practice this excludes a finite, explicit set of candidates.
\end{enumerate}

\begin{theorem}\label{thm:exp-poly}
Let $f(x)=\sum_{k=1}^{m}P_k(x)e^{\beta_kx}$ be real-valued, with $P_k\in\Qbar[x]\setminus\{0\}$ and
distinct $\beta_k\in\Qbar\setminus\{0\}$, and put $Q_k=P_k'+\beta_kP_k$.
\begin{enumerate}
  \item For $\lambda\in\Qbar\setminus\{0\}$, every real $c\ne0$ with $f(c)=\lambda$ is transcendental.
  \item Every algebraic $c\ne0$ with $f'(c)=0$ is a common zero of $Q_1,\dots,Q_m$.
  \item Let $a<b$ be algebraic with $f(a)\ne f(b)$, and let
        $Z=\{0\}\cup\{\gamma/\beta_k:\gamma\in\{\beta_ja,\beta_jb\}_{j}\}$. Then every $c\in(a,b)\setminus Z$
        with $(b-a)f'(c)=f(b)-f(a)$ is transcendental.
\end{enumerate}
\end{theorem}

\begin{proof}
(1) If $c\ne0$ is algebraic, then $\sum_kP_k(c)e^{\beta_kc}-\lambda e^{0}=0$ is a relation with distinct algebraic
exponents, so Lemma~\ref{lem:tools}(b) forces $\lambda=0$. (2) Similarly, $\sum_kQ_k(c)e^{\beta_kc}=0$
forces all $Q_k(c)=0$. (3) Write $f(b)-f(a)=\sum_{\gamma\in E_0}C_\gamma e^{\gamma}$ over
$E_0=\{\beta_ja,\beta_jb\}$, collecting equal exponents; some $C_\gamma\ne0$ since $f(a)\ne f(b)$. For
algebraic $c\notin Z$ the exponents $\beta_kc$ are distinct and not in $E_0$, so
$(b-a)\sum_kQ_k(c)e^{\beta_kc}-\sum_\gamma C_\gamma e^{\gamma}=0$ contradicts
Lemma~\ref{lem:tools}(b).
\end{proof}

\begin{corollary}\label{cor:exp-mvt}
For algebraic $a<b$, the mean value point $c=\log\frac{e^b-e^a}{b-a}$ of $e^x$ is transcendental;
for example $\log(e-1)$ is transcendental. For algebraic $x\ne0$, the point $c$ between $0$ and
$x$ in $e^x=\sum_{k=0}^{n}\frac{x^k}{k!}+\frac{e^cx^{n+1}}{(n+1)!}$ is transcendental. The Rolle points
of $\sin$ are transcendental, while $xe^{-x}$ has the algebraic Rolle point $1$.
\end{corollary}

\begin{proof}
For the mean value point apply Theorem~\ref{thm:exp-poly}(3) with $f(x)=e^x$, where
$Z=\{0,a,b\}$; since $c\in(a,b)$, only $c=0$ (when $a<0<b$) needs a separate argument, and $c=0$
would mean $e^b-e^a-(b-a)e^0=0$, which Lemma~\ref{lem:tools}(b) excludes because $a,b,0$ are
distinct algebraic numbers. For the Taylor point, $c\ne0$ lies strictly between $0$ and $x$, and if
$c$ were algebraic, $\frac{x^{n+1}}{(n+1)!}e^c-e^x+\sum_{k=0}^n\frac{x^k}{k!}e^0=0$ would be a vanishing
combination of exponentials with the distinct algebraic exponents $c,x,0$ and the nonzero
coefficient $-1$ of $e^x$. The Rolle points of $\sin$ are the numbers $\frac{\pi}{2}+k\pi$.
\end{proof}

\begin{proposition}\label{prop:means}
Let $0<a<b$ be algebraic. The mean value point of $\log$ on $[a,b]$, the logarithmic mean
$L(a,b)=\frac{b-a}{\log b-\log a}$, and the integral mean value point of $\log$, the identric
mean $I(a,b)=e^{-1}(b^b/a^a)^{1/(b-a)}$, are transcendental.
\end{proposition}

\begin{proof}
If $L(a,b)$ were algebraic, $\log(b/a)$ would be algebraic, contradicting
Lemma~\ref{lem:tools}(a). For $c=I(a,b)$ one has $(b-a)\log c=b\log b-a\log a-(b-a)$; if $c$ were
algebraic, $(b-a)+(b-a)\log c-b\log b+a\log a=0$ would be a vanishing linear form in logarithms of
algebraic numbers with algebraic coefficients and nonzero constant term $b-a$. Writing $\log a$,
$\log b$, $\log c$ as $\Q$-linear combinations of a $\Q$-linearly independent subset of them
(they need not be independent themselves) gives a form of the same kind in independent
logarithms, still with constant term $b-a\ne0$, which contradicts Lemma~\ref{lem:tools}(d).
\end{proof}

\begin{proposition}\label{prop:gd-mvt}
\begin{enumerate}
  \item If $0\le q_1<q_2<\frac12$ are rational, the mean value point $c$ of $g$ on
        $[q_1\pi,q_2\pi]$ has $\sec c$ transcendental; in particular $c\notin\Q\pi$.
  \item If $1\le b_1<b_2$ are algebraic, the mean value point $c$ of $\gd$ on
        $[\log b_1,\log b_2]$ has $\cosh c$, hence $e^{c}$, transcendental.
  \item Under Schanuel's conjecture, the point $c$ in (1) is transcendental.
\end{enumerate}
\end{proposition}

\begin{proof}
(1) $g(q_j\pi)=\log\alpha_j$ with $\alpha_j=\sec q_j\pi+\tan q_j\pi$ algebraic, and
$\sec c=\log(\alpha_2/\alpha_1)/((q_2-q_1)\pi)$. If $\theta=\sec c$ were algebraic, then
$\log\frac{\alpha_2}{\alpha_1}+i\theta(q_2-q_1)\log(-1)=0$, a vanishing linear form in the
$\Q$-linearly independent logarithms $\log\frac{\alpha_2}{\alpha_1}$ (real, nonzero) and
$\log(-1)=i\pi$, contradicting Lemma~\ref{lem:tools}(d).
(2) With $u_j=e^{i\gd(\log b_j)}\in\Qbar$ by \eqref{eq:gd-exp}, the mean value equation gives
$\theta\log\frac{b_2}{b_1}+i\log\frac{u_2}{u_1}=0$ for $\theta=\sech c$; argue as in (1).
(3) If $c$ were algebraic, put $\ell=\log\frac{\alpha_2}{\alpha_1}$. The numbers $ic$, $i\pi$, $\ell$
are $\Q$-linearly independent, and
$\Q(ic,i\pi,\ell,e^{ic},-1,\frac{\alpha_2}{\alpha_1})$ is algebraic over $\Q(\pi,e^{ic})$ because
$\ell=(q_2-q_1)\pi\sec c$; its transcendence degree is at most $2$, contradicting
Conjecture~\ref{conj:schanuel}.
\end{proof}

\subsection{The points $\xi_r$}

\begin{definition}\label{def:xi}
For $r\ge1$ let $\xi_r\in(0,\frac{\pi}{2})$ be the unique point with
\[
  C_r=-2r\int_0^{\pi/2}t^{2r-1}g(t)\,dt=-2r\,g(\xi_r)\int_0^{\pi/2}t^{2r-1}\,dt
     =-\Bigl(\frac{\pi}{2}\Bigr)^{2r}g(\xi_r),
\]
which exists by the weighted integral mean value theorem, applied to the positive weight
$t^{2r-1}$ and the continuous increasing function $g$ on $[0,\frac{\pi}{2})$. Put
$\Lambda_r=g(\xi_r)=-(\frac{2}{\pi})^{2r}C_r$.
\end{definition}

Thus $(\xi_r,\Lambda_r)$ is a Gudermann pair and $\xi_r=\gd(\Lambda_r)$. By
Theorem~\ref{thm:Cr-inverse},
\begin{equation}\label{eq:Lambda}
  \Lambda_r=2\sum_{j=1}^{r}(-1)^{j+1}\frac{(2r)!}{(2r-2j)!}\Bigl(\frac{2}{\pi}\Bigr)^{2j}\lambda(2j+1),
\end{equation}
a $\Q$-linear combination of $\zeta(3)/\pi^2,\dots,\zeta(2r+1)/\pi^{2r}$. For example
\[
  \Lambda_1=\frac{14\zeta(3)}{\pi^2},\qquad \xi_1=\gd\Bigl(\frac{14\zeta(3)}{\pi^2}\Bigr)\approx1.2112180,
  \qquad
  \Lambda_2=\frac{84\zeta(3)}{\pi^2}-\frac{744\zeta(5)}{\pi^4},\qquad \xi_2\approx1.3730675 .
\]

\begin{remark}[Ramanujan's formula]\label{rem:ramanujan}
Ramanujan's formula for $\zeta(4k+3)$ \cite[Ch.~14, Entry~21(i)]{BerndtII}, in the case
$\alpha=\beta=\pi$, gives
$\zeta(3)=\frac{7\pi^3}{180}-2L$ with $L=\sum_{\ell\ge1}\frac{1}{\ell^3(e^{2\pi\ell}-1)}$. Hence
\[
  \Lambda_1=\frac{49\pi}{90}-\frac{28L}{\pi^2},\qquad
  \xi_1=\gd\Bigl(\frac{49\pi}{90}-\frac{28L}{\pi^2}\Bigr).
\]
Since $\Lambda_1+28L/\pi^2=\frac{49\pi}{90}$ is transcendental, at least one of $\Lambda_1$ and
$L/\pi^2$ is transcendental. This uses only the transcendence of $\pi$, as in the analogous
statement for $\zeta(4k+3)$ and the corresponding Lambert series; deeper results of this kind
for Eichler integrals of Eisenstein series are due to Gun, Murty and Rath
\cite{GunMurtyRath}. The terms $\zeta(4k+3)$ in \eqref{eq:Lambda} can be treated in the same
way, and the terms $\zeta(4k+1)$ through Grosswald's generalizations
\cite{Grosswald70,Grosswald72}. None of this decides whether $\Lambda_1$ itself is
transcendental, so Theorem~\ref{thm:xi-dichotomy} below is not affected.
\end{remark}

\begin{theorem}[Dichotomy]\label{thm:xi-dichotomy}
For every $r\ge1$:
\begin{enumerate}
  \item if one of $\xi_r$, $\sin\xi_r$, $\cos\xi_r$, $\tan\xi_r$, $e^{i\xi_r}$ is algebraic, then
        $\Lambda_r=-(\frac{2}{\pi})^{2r}C_r$ is transcendental;
  \item equivalently, if $C_r\in\Qbar\,\pi^{2r}$, then $\xi_r$, $\sin\xi_r$, $\cos\xi_r$, $\tan\xi_r$
        and $e^{i\xi_r}$ are transcendental, and $\xi_r\notin\Q\pi$.
\end{enumerate}
In particular at least one of $\xi_r$ and $C_r/\pi^{2r}$ is transcendental (equivalently, of $\xi_r$
and $\Lambda_r=\gd^{-1}(\xi_r)$, since $C_r/\pi^{2r}=-\Lambda_r/4^r$); for $r=1$, at
least one of $\xi_1$ and $\zeta(3)/\pi^2$ is transcendental.
\end{theorem}

\begin{proof}
Apply Theorems~\ref{thm:gd-x-alg} and~\ref{thm:gd-trig-alg} to the pair $(\xi_r,\Lambda_r)$;
$\xi_r\in\Q\pi$ would make $e^{i\xi_r}$ a root of unity.
\end{proof}

\begin{remark}\label{rem:dichotomy-status}
Neither alternative is known unconditionally. The linear independence of $1$, $\zeta(2)$ and
$\zeta(3)$ over $\Q$, established by a proof formalized in Lean~4 by Tang \cite{Tang} in the wake of
Fauzan's determinant method \cite{Fauzan}, shows that $\zeta(3)/\pi^2$ is irrational (see also \cite{Lai134}); hence
$\Lambda_1=14\zeta(3)/\pi^2$ is irrational. The dichotomy, however, concerns transcendence:
it is not known unconditionally whether $\zeta(3)/\pi^2$ is transcendental, and the irrationality
of $\zeta(3)/\pi^3$ is open \cite{Lai134}. The identity
$\zeta(3)=\frac{\pi^2}{14}\log(\sec\xi_1+\tan\xi_1)$ holds by definition of $\xi_1$; if $\xi_1$ were
algebraic, the dichotomy would make $\zeta(3)/\pi^2$ transcendental, so an algebraic $\xi_1$ would
give an unconditional transcendence result that is not expected to be within reach.

If the claimed proof \cite{OAIzeta} is accepted, the second alternative holds for every $r$:
$\Lambda_r$ is transcendental, indeed transcendental over $\Q(\pi)$, and $\zeta(3)/\pi^3$ is
transcendental. Indeed, $\zeta(3)/\pi^3=\Lambda_1/(14\pi)=-2C_1/(7\pi^3)$, and this quotient cannot be algebraic, because $\pi$ and $C_1=-\frac72\zeta(3)$ are algebraically
independent (Proposition~\ref{prop:claimed}(1)). The transcendence of $\Lambda_1$ alone would not
suffice; what is used is its transcendence over $\Q(\pi)$. Thus $\zeta(3)\ne a\pi^3$ for every
algebraic $a$, and even $\zeta(3)$ is transcendental over $\Q(\pi)$. The same holds for the series of
Theorem~\ref{thm:beta-series}: since $2H_{2r}-H_r\in\Q$, the sum
$S_r=\sum_{m\ge0}\frac{1-\beta(2m+1)}{(2m+1)(2m+2r+1)}=(2H_{2r}-H_r-\Lambda_r)/(4r)$ is
transcendental over $\Q(\pi)$, and so is the sum in \eqref{eq:Cr-beta}, which equals
$-\Lambda_r/2$, although by \eqref{eq:Cr-pi} each of its terms lies in $\Q(\pi)$. The dichotomy is then settled, but the question
whether $\xi_r$ itself is transcendental is not affected (Remark~\ref{rem:xi-open}).
\end{remark}

\begin{remark}[A dual form of $\Lambda_r$]\label{rem:dual}
The roles of the two members of the pair $(\xi_r,\Lambda_r)$ can be made symmetric. With
$t=\frac{\pi}{2}u$, $\Lambda_r=\int_0^1 2ru^{2r-1}g(\frac{\pi}{2}u)\,du$. Substituting
$u=\frac{2}{\pi}\gd(y)$, so that $g(\frac{\pi}{2}u)=y$, and integrating by parts (the boundary
term vanishes because $1-\frac{2}{\pi}\gd(y)=O(e^{-y})$) gives
\[
  \Lambda_r=\int_0^\infty\Bigl(1-\Bigl(\frac{2}{\pi}\gd(y)\Bigr)^{2r}\Bigr)dy .
\]
Probabilistically: if $T$ is $\frac{\pi}{2}$ times the maximum of $2r$ independent random
variables uniform on $[0,1]$, then $T$ has density $2r\,t^{2r-1}/(\frac{\pi}{2})^{2r}$ on
$[0,\frac{\pi}{2}]$, $\Lambda_r=\mathbb{E}[\gd^{-1}(T)]$, and $\xi_r=\gd(\mathbb{E}[\gd^{-1}(T)])$ is
the quasi-arithmetic mean of $T$ generated by $\gd^{-1}$.
Equivalently, if $U$ is uniform on $[0,1]$, then $Y=\gd^{-1}(\frac{\pi}{2}U)$ has distribution
function $\frac{2}{\pi}\gd(y)$, so $\frac{2}{\pi}Y$ has the half hyperbolic secant distribution of
\cite[Remark~4.3]{WeiI}. Since $\gd^{-1}$ is increasing, the dual form says
\[
  \Lambda_r=\mathbb{E}\bigl[\max(Y_1,\dots,Y_{2r})\bigr]
  =\frac{\pi}{2}\,\mathbb{E}\bigl[\max(X_1,\dots,X_{2r})\bigr],
\]
with $X_1,\dots,X_{2r}$ independent half hyperbolic secant variables. For $r=1$ this is the
representation $\zeta(3)=\frac{\pi^3}{28}\int_0^\infty\bigl(1-F_X(x)^2\bigr)\,dx$ of
G\'omez-D\'eniz and Sarabia \cite[(35)]{GomezDenizSarabia}. Their value of the Gini index,
$\operatorname{Gini}(X)=\frac{7\zeta(3)}{2\pi G}-1$ with $G$ Catalan's constant
\cite[Theorem~6]{GomezDenizSarabia}, becomes
$1+\operatorname{Gini}(X)=\mathbb{E}[\max(X_1,X_2)]/\mathbb{E}[X]=\frac{\pi\Lambda_1}{4G}$, since
$\mathbb{E}[X]=8G/\pi^2$.

Since $\gd(y)=\frac{\pi}{2}-2\arctan e^{-y}$, we have
$\frac{2}{\pi}\gd(y)=1-\frac{4}{\pi}\arctan e^{-y}$, and the binomial theorem gives
\[
  \Lambda_r=\sum_{k=1}^{2r}(-1)^{k+1}\binom{2r}{k}\Bigl(\frac{4}{\pi}\Bigr)^{k}A_k,
  \qquad
  A_k=\int_0^\infty\arctan(e^{-y})^k\,dy=\frac{1}{2^k}\int_0^{\pi/2}\frac{\theta^k}{\sin\theta}\,d\theta ,
\]
where the last form follows from $\theta=2\arctan e^{-y}$, $dy=-d\theta/\sin\theta$. Thus
$A_1=G$, and for $r=1$ the identity $\Lambda_1=\frac{14\zeta(3)}{\pi^2}$ gives
$A_2=\frac{\pi G}{2}-\frac{7}{8}\zeta(3)$, which is the classical evaluation recalled in
Remark~\ref{rem:classical}. For each $r\ge2$ the identity gives one linear relation over
$\Q(\pi)$ between $A_{2r-1}$ and $A_{2r}$, given $A_1,\dots,A_{2r-2}$. The individual $A_k$
involve Catalan-type constants such as $G$; by \eqref{eq:Lambda} these contributions cancel in
$\Lambda_r$, leaving only $\zeta(3)/\pi^2,\dots,\zeta(2r+1)/\pi^{2r}$. This places the pairs
$(\xi_r,\Lambda_r)$ among the periods attached to the fourth roots of unity, in line with
Section~\ref{sec:conj}; it yields identities, but no new arithmetic information about
$\xi_r$ or $\Lambda_r$.
\end{remark}

\subsection{A classification for Gudermann pairs}
Fix $r\ge1$ and, for a Gudermann pair $(x,y)$, put
\[
  z_r=-g(x)\Bigl(\frac{\pi}{2}\Bigr)^{2r}=-y\Bigl(\frac{\pi}{2}\Bigr)^{2r}.
\]
For the pair $(\xi_r,\Lambda_r)$ this is $z_r=C_r$. Table~\ref{tab:gd-pair} lists the eight
algebraic (A) / transcendental (T) combinations for $(x,y,z_r)$.

\begin{table}[ht]
\centering
\caption{Arithmetic nature of a Gudermann pair $x=\gd(y)$, $y=\gd^{-1}(x)$, and of
$z_r=-\gd^{-1}(x)(\frac{\pi}{2})^{2r}$.}\label{tab:gd-pair}
\renewcommand{\arraystretch}{1.3}
\small
\begin{tabularx}{\textwidth}{c c c c >{\raggedright\arraybackslash}p{2.4cm}
                               >{\raggedright\arraybackslash}X}
\toprule
Case & $x$ & $y$ & $z_r$ & Status & Reason or example\\
\midrule
1 & A & A & A & impossible & Theorem~\ref{thm:gd-x-alg}; also $y\in\Qbar$ forces $z_r$
  transcendental.\\
2 & A & A & T & impossible & Theorem~\ref{thm:gd-x-alg}.\\
3 & A & T & A & open; empty under Schanuel & Proposition~\ref{prop:case3}.\\
4 & A & T & T & occurs & Every algebraic $x$, for all $r$ except at most one
  (Lemma~\ref{lem:one-r}); e.g.\ $x=1$.\\
5 & T & A & A & impossible & $y\in\Qbar$ and $\pi$ transcendental give $z_r\notin\Qbar$.\\
6 & T & A & T & occurs & Every algebraic $y$; e.g.\ $y=1$, $x=2\arctan e-\frac{\pi}{2}$.\\
7 & T & T & A & 3 or 7 occurs; 7 under Schanuel & Exactly the pairs with
  $y\in\Qbar\,\pi^{-2r}$ (Proposition~\ref{prop:cases37}).\\
8 & T & T & T & occurs & All but countably many $y$; e.g.\ $(\frac{\pi}{6},\frac12\log3)$ for all
  $r$ except at most one.\\
\bottomrule
\end{tabularx}
\end{table}

\begin{lemma}\label{lem:one-r}
For a fixed Gudermann pair, $z_r$ is algebraic for at most one $r\ge1$.
\end{lemma}

\begin{proof}
Since $y>0$, every $z_r\ne0$. If $z_r$ and $z_s$ were algebraic with $r<s$, then
$z_s/z_r=(\frac{\pi}{2})^{2(s-r)}$ would be algebraic, so $\pi$ would be algebraic.
\end{proof}

This lemma concerns a fixed pair. It does not apply to the family $(\xi_r,\Lambda_r)$, whose
pair changes with $r$: there $C_s/C_r=(\Lambda_s/\Lambda_r)(\frac{\pi}{2})^{2(s-r)}$, and whether two of
the $C_r$ can both be algebraic is a question about odd zeta values.

\begin{proposition}\label{prop:cases37}
Let $\beta>0$ be algebraic and $y=\beta(\frac{2}{\pi})^{2r}$, $x=\gd(y)$. Then $z_r=-\beta$ is
algebraic and $y$ is transcendental, so the pair lies in Case~3 or Case~7 according as $x$
is algebraic or not; every pair with $z_r$ algebraic arises this way. Hence at least one of
Cases~3 and~7 is nonempty.
\end{proposition}

\begin{proof}
If $y$ were algebraic, $(\frac{\pi}{2})^{2r}=\beta/y$ would be algebraic. For the converse, take
$\beta=-z_r$.
\end{proof}

\begin{proposition}\label{prop:case3}
Assume Schanuel's conjecture. If $(x,y)$ is a Gudermann pair with $x$ algebraic, then $\pi$,
$y$ and $e^{y}$ are algebraically independent. In particular $z_r$ is not algebraic over
$\Q(\pi)$ for any $r$, and Case~3 is empty.
\end{proposition}

\begin{proof}
The numbers $ix$, $2y$, $i\pi$ are linearly independent over $\Q$: in
$a\,ix+b\,2y+c\,i\pi=0$ the real part gives $b=0$, and $ax+c\pi=0$ forces $a=c=0$ because
$x>0$ is algebraic. By Conjecture~\ref{conj:schanuel},
$\trdeg\Q(ix,2y,i\pi,e^{ix},e^{2y},-1)\ge3$. Here $x$ and $i$ are algebraic, and $e^{ix}$ is
algebraic over $\Q(e^{2y})$ by \eqref{eq:gd-uv}. Hence the field is algebraic over
$\Q(\pi,y,e^{y})$, which therefore has transcendence degree $3$. Since $z_r=-y(\frac{\pi}{2})^{2r}$,
$z_r$ is not algebraic over $\Q(\pi)$.
\end{proof}

\begin{theorem}[Classification under Schanuel's conjecture]\label{thm:schanuel-class}
Assume Schanuel's conjecture and fix $r\ge1$. For a Gudermann pair exactly one of the
following holds: $x\in\Qbar$ (Case~4); $y\in\Qbar$ (Case~6); $y\in\Qbar\,\pi^{-2r}$ (Case~7); or none
of these (Case~8). Cases~1, 2, 3 and~5 are empty. Moreover, writing
$\overline{\Q(\pi)}$ for the algebraic closure of $\Q(\pi)$:
\begin{enumerate}
  \item if $z_r\in\Qbar$, then $x$ is transcendental (Case~7);
  \item if $z_r\in\overline{\Q(\pi)}\setminus\Qbar$, then $x$ is transcendental (Case~6 or~8);
  \item if $z_r\notin\overline{\Q(\pi)}$, the pair is in Case~4 or~8 according as $x\in\Qbar$ or not.
\end{enumerate}
\end{theorem}

\begin{proof}
Cases~1, 2, 5 are excluded unconditionally and Case~3 by Proposition~\ref{prop:case3}. The four
conditions are mutually exclusive, and each places the pair in the stated case by
Theorem~\ref{thm:gd-x-alg}, Lemma~\ref{lem:one-r} and Proposition~\ref{prop:case3}. Items (1) and
(2) follow from Proposition~\ref{prop:case3}, which shows that $z_r\in\overline{\Q(\pi)}$ forces
$x\notin\Qbar$.
\end{proof}

\begin{example}\label{ex:schanuel-pi-e}
Assume Schanuel's conjecture. Then $\gd(\pi)$ and $\gd(e)$ are transcendental, and the pairs
$(\gd(\pi),\pi)$ and $(\gd(e),e)$ lie in Case~8 for every $r$. For $y=\pi$: if $x=\gd(\pi)$ were
algebraic, then $ix$, $2\pi$, $i\pi$ would be $\Q$-linearly independent, and the field they generate
with their exponentials would be algebraic over $\Q(\pi,e^{2\pi})$, of transcendence degree at most
$2$, contradicting Schanuel's conjecture. For $y=e$, argue in the same way with $ix$, $i\pi$, $1$, $2e$;
the field is then algebraic over $\Q(\pi,e,e^{2e})$, of transcendence degree at most $3$. Finally,
Schanuel's conjecture makes $e$ and $\pi$ algebraically independent, so $e\notin\Qbar\pi^{-2r}$.
\end{example}

\begin{remark}
Schanuel's conjecture settles the structure of Table~\ref{tab:gd-pair}, but placing a
specific pair requires deciding whether particular numbers are algebraic. For
$(\xi_r,\Lambda_r)$, Schanuel's conjecture alone leaves Cases~4, 6, 7 and~8 open, because it
does not decide whether $\Lambda_r$ or $C_r$ is algebraic. Conjecture~\ref{conj:period} excludes
Cases~6 and~7 (Section~\ref{sec:conj}); excluding Case~4 would require a conjecture
combining periods and exponentials, such as Andr\'e's generalized period conjecture
\cite{Andre}. The point $\gd(4G/\pi)$, which is the integral mean value point of $g$ on
$[0,\frac{\pi}{2}]$ because $\int_0^{\pi/2}g=2G$, is in the same situation.

If the claimed proofs \cite{OAISchanuel,OAIzeta} are accepted, both conjectures hold, and the
pair $(\xi_r,\Lambda_r)$ lies in Case~8 if $\xi_r$ is transcendental and in Case~4 otherwise
(Corollary~\ref{cor:period-xi}). This does not extend to $\gd(4G/\pi)$: Catalan's constant
$G=\beta(2)$ is a period of level $4$ and lies outside the scope of \cite{OAIzeta}.
\end{remark}

\subsection{Asymptotics of $\xi_r$}

\begin{proposition}\label{prop:xi-asymp}
As $r\to\infty$,
\[
  \Lambda_r=H_{2r}+\log\frac4\pi-\frac{\pi^2}{24(2r+1)(2r+2)}+O(r^{-4}),
  \qquad
  \frac{\pi}{2}-\xi_r=2\arctan e^{-\Lambda_r}\sim\frac{\pi}{2}\cdot\frac{e^{-\gamma}}{2r}.
\]
More precisely, if $\log\bigl(\frac{s}{2}\cot\frac{s}{2}\bigr)=\sum_{k\ge1}c_ks^{2k}$ (so $c_1=-\frac1{12}$),
then
\[
  \Lambda_r=H_{2r}+\log\frac4\pi+\sum_{k\ge1}c_k\Bigl(\frac{\pi}{2}\Bigr)^{2k}\frac{(2k)!\,(2r)!}{(2r+2k)!}.
\]
\end{proposition}

\begin{proof}
With $t=\frac{\pi}{2}u$, $\Lambda_r=-(\frac{2}{\pi})^{2r}C_r=\int_0^12ru^{2r-1}g(\frac{\pi}{2}u)\,du$, an
expectation for the Beta$(2r,1)$ density, for which
$\int_0^12ru^{2r-1}(-\log(1-u))\,du=H_{2r}$ and $\int_0^12ru^{2r-1}(1-u)^{j}\,du=\frac{j!(2r)!}{(2r+j)!}$.
With $s=\frac{\pi}{2}-t=\frac{\pi}{2}(1-u)\in[0,\frac{\pi}{2}]$,
$g(t)=\log\cot\frac{s}{2}=\log\frac2s+\log(\frac{s}{2}\cot\frac{s}{2})$, so
\[
  g\bigl(\tfrac{\pi}{2}u\bigr)=-\log(1-u)+\log\frac4\pi+\sum_{k\ge1}c_k\Bigl(\frac{\pi}{2}\Bigr)^{2k}(1-u)^{2k}.
\]
The series has radius of convergence $\pi$ in $s$, so it converges uniformly for
$s\in[0,\frac{\pi}{2}]$ and can be integrated term by term. This gives the exact series; its
$k$-th term is $O(r^{-2k})$, which gives the asymptotic expansion. Finally
$g(\xi)=\log\cot\frac{\pi/2-\xi}{2}$ gives $\frac{\pi}{2}-\xi_r=2\arctan e^{-\Lambda_r}$, and
$e^{-\Lambda_r}\sim\frac{\pi}{4}e^{-H_{2r}}\sim\frac{\pi}{4}\cdot\frac{e^{-\gamma}}{2r}$.
\end{proof}

Combined with \eqref{eq:Lambda}, Proposition~\ref{prop:xi-asymp} expresses each alternating
combination of odd zeta values in \eqref{eq:Lambda} through $H_{2r}$, $\log\frac4\pi$ and a rapidly
convergent series with coefficients in $\Q[\pi^2]$. Numerically, for $r=5$ the two sides of
the asymptotic formula, without the error term, are $3.1673871$ and $3.1674173$; the exact
series agrees with \eqref{eq:Lambda} to within $10^{-10}$ for $1\le r\le5$
(Table~\ref{tab:numerics}).

\subsection{The mean value points of the integrals $I_n$}\label{subsec:eta}

The integral $I_n$ of Theorem~\ref{thm:intrep} admits the same treatment as $C_r$, with the
whole polynomial $-P_{2n}'$ as weight.

\begin{proposition}\label{prop:eta}
For $n\ge1$,
\begin{equation}\label{eq:In-parts}
  I_n=\int_0^{\pi/2}P_{2n}(t)\sec t\,dt=\int_0^{\pi/2}\bigl(-P_{2n}'(t)\bigr)\,g(t)\,dt,
\end{equation}
and there is a unique $\eta_n\in(0,\frac{\pi}{2})$ with $I_n=\beta(2n+1)\,g(\eta_n)$. Equivalently,
\begin{equation}\label{eq:eta}
  Y_n:=g(\eta_n)=\frac{\pi}{2}\cdot\frac{\lambda(2n+1)}{\beta(2n+1)}
  =\kappa_n\,\frac{\zeta(2n+1)}{\pi^{2n}},\qquad
  \kappa_n=\frac{(1-2^{-2n-1})\,4^{n+1}(2n)!}{2\,|E_{2n}|}\in\Q,
\end{equation}
and $\eta_n=\gd(Y_n)$. In terms of $L_n=\lambda(2n+1)/\pi^{2n+1}$ (\cite[Section~5]{WeiI}),
$Y_n=\frac{\pi}{2}L_n/c_n$ with $c_n=\beta(2n+1)/\pi^{2n+1}=|E_{2n}|/(4^{n+1}(2n)!)\in\Q$.
For example $Y_1=14\zeta(3)/\pi^2$ and $Y_2=744\zeta(5)/(5\pi^4)$.
\end{proposition}

\begin{proof}
Integrate by parts with $u=g$, $u'=\sec t$, on $[0,b]$ and let $b\to\frac{\pi}{2}$. The boundary
term at $0$ vanishes because $g(0)=0$. At $\frac{\pi}{2}$ the product $P_{2n}\,g$ is of the form
$0\cdot\infty$, so the vanishing $P_{2n}(\frac{\pi}{2})=0$ alone is not enough: with
$s=\frac{\pi}{2}-t$, \cite[Lemma~4.1(3)]{WeiI} and Appendix~\ref{app:aux} give
$P_{2n}(t)=\lambda(2n)s+O(s^3)$ and $g(t)=\log\frac2s+O(s^2)$, so
$P_{2n}(t)g(t)=O(s\log\frac1s)\to0$. This proves \eqref{eq:In-parts}.

By \cite[Lemma~4.1(1)--(2)]{WeiI}, $w=-P_{2n}'=\int_0^tP_{2n-2}$ is a polynomial that is positive
on $(0,\frac{\pi}{2}]$, and $\int_0^{\pi/2}w=P_{2n}(0)-P_{2n}(\frac{\pi}{2})=\beta(2n+1)$. Since $g$ is
continuous and strictly increasing on $[0,\frac{\pi}{2})$ and $\int_0^{\pi/2}w\,g=I_n<\infty$,
Lemma~\ref{lem:wmvt} gives a unique $\eta_n$ with $I_n=g(\eta_n)\,\beta(2n+1)$. Then
\eqref{eq:eta} follows from Theorem~\ref{thm:intrep}, \eqref{eq:beta-odd} and
$\lambda(2n+1)=(1-2^{-2n-1})\zeta(2n+1)$.
\end{proof}

\begin{remark}[Relation with the points $\xi_r$]
For $n=1$ the weight is $-P_2'(t)=\frac{\pi}{4}t$, proportional to the weight of $\xi_1$, so $\eta_1=\xi_1$ and
$Y_1=\Lambda_1$. For $n\ge2$ the points are new. Expanding $-P_{2n}'$ and using
Definition~\ref{def:xi} gives the decomposition of Theorem~\ref{thm:convolution} in the form
\[
  Y_n=\sum_{r=1}^{n}\omega_{n,r}\Lambda_r,\qquad
  \omega_{n,r}=(-1)^{r-1}\frac{\beta(2n+1-2r)}{(2r)!\,\beta(2n+1)}\Bigl(\frac{\pi}{2}\Bigr)^{2r}.
\]
The weights satisfy $\sum_r\omega_{n,r}=1$, which is $P_{2n}(\frac{\pi}{2})=0$, but they alternate
in sign. So $Y_n$ is an affine, not a convex, combination of the $\Lambda_r$, and $\eta_n$ need not
lie between the $\xi_r$.
\end{remark}

\begin{proposition}[Behavior as $n\to\infty$]\label{prop:eta-asymp}
With $s=2n+1$,
\[
  Y_n-\frac{\pi}{2}=\frac{\pi}{\beta(s)}\sum_{k\equiv3\ (\mathrm{mod}\ 4)}\frac{1}{k^{s}}
  =\frac{\pi}{3^{s}}\bigl(1+O((3/7)^{s})\bigr),
\]
so $Y_n\to\frac{\pi}{2}$ and
\[
  \eta_n\to\eta_\infty=\gd\Bigl(\frac{\pi}{2}\Bigr)=\arctan\sinh\frac{\pi}{2}=1.1608753909\ldots,
  \qquad
  \eta_n-\eta_\infty\sim\operatorname{sech}\Bigl(\frac{\pi}{2}\Bigr)\,\pi\,3^{-2n-1}.
\]
\end{proposition}

\begin{proof}
$\lambda(s)-\beta(s)=2\sum_{k\equiv3\,(4)}k^{-s}$, so
$Y_n-\frac{\pi}{2}=\frac{\pi}{2}\cdot\frac{\lambda(s)-\beta(s)}{\beta(s)}$ has the stated form, and
$\beta(s)=1+O(3^{-s})$, $7^{-s}=3^{-s}(3/7)^{s}$. The last statement follows from $\gd'=\operatorname{sech}$.
\end{proof}

By contrast, $\xi_r\to\frac{\pi}{2}$ (Proposition~\ref{prop:xi-asymp}). Numerically:
\begin{center}
\small
\begin{tabular}{rlll}
\toprule
$n$ & $Y_n=g(\eta_n)$ & $\eta_n$ & $Y_n-\frac{\pi}{2}$\\
\midrule
1 & $1.705113595270$ & $1.211217962272$ & $1.34\times10^{-1}$\\
2 & $1.583988191733$ & $1.166101134060$ & $1.32\times10^{-2}$\\
3 & $1.572237453065$ & $1.161449353416$ & $1.44\times10^{-3}$\\
4 & $1.570956023550$ & $1.160939031344$ & $1.60\times10^{-4}$\\
5 & $1.570814062877$ & $1.160882459393$ & $1.77\times10^{-5}$\\
8 & $1.570796351122$ & $1.160875400664$ & $2.43\times10^{-8}$\\
\bottomrule
\end{tabular}
\end{center}
The values of $I_n$ obtained by quadrature of \eqref{eq:In-parts} agree with
$\frac{\pi}{2}\lambda(2n+1)$ to $12$ digits for $1\le n\le8$, and $\eta_1$ agrees with $\xi_1$ in
Table~\ref{tab:numerics}.

\begin{theorem}\label{thm:eta-arith}
For every $n\ge1$, $(\eta_n,Y_n)$ is a Gudermann pair, and:
\begin{enumerate}
  \item if one of $\eta_n$, $\sin\eta_n$, $\cos\eta_n$, $\tan\eta_n$, $e^{i\eta_n}$ is algebraic, then
        $\zeta(2n+1)/\pi^{2n}$ is transcendental; in particular at least one of $\eta_n$ and
        $\zeta(2n+1)/\pi^{2n}$ is transcendental;
  \item assume Schanuel's conjecture; if $\eta_n$ is algebraic, then $\zeta(2n+1)$ is not algebraic
        over $\Q(\pi)$. Equivalently, if $\zeta(2n+1)$ is algebraic over $\Q(\pi)$, in particular if
        $L_n\in\Q$, that is, if $\lambda(2n+1)$ and $\beta(2n+1)$ are linearly dependent over $\Q$,
        then $\eta_n$ is transcendental;
  \item assume Schanuel's conjecture; then the limit point $\eta_\infty=\gd(\frac{\pi}{2})$ is
        transcendental.
\end{enumerate}
\end{theorem}

\begin{proof}
(1) Apply Theorems~\ref{thm:gd-x-alg} and~\ref{thm:gd-trig-alg} to the pair $(\eta_n,Y_n)$;
since $\kappa_n\in\Q^\times$, $Y_n$ and $\zeta(2n+1)/\pi^{2n}$ are algebraic together.
(2) By Proposition~\ref{prop:case3}, if $\eta_n$ is algebraic then $\pi$ and $Y_n$ are algebraically
independent, so $\zeta(2n+1)=\kappa_n^{-1}\pi^{2n}Y_n$ is not algebraic over $\Q(\pi)$. If
$L_n\in\Q$, then $\zeta(2n+1)\in\Q\,\pi^{2n+1}$.
(3) Apply Proposition~\ref{prop:case3} to the pair $(\gd(\frac{\pi}{2}),\frac{\pi}{2})$: if $\gd(\frac{\pi}{2})$
were algebraic, then $\pi$ and $\frac{\pi}{2}$ would be algebraically independent, which is absurd.
\end{proof}

\begin{remark}
For $n=1$, item~(1) is Theorem~\ref{thm:xi-dichotomy} for $r=1$ again, since $\eta_1=\xi_1$. For
$n\ge2$ it is a new dichotomy for each odd zeta value separately, whereas
Theorem~\ref{thm:xi-dichotomy} concerns the combinations $\Lambda_r$ of \eqref{eq:Lambda}. Item~(2)
connects the mean value points directly with the question, open already for $n=1$
\cite{Lai134}, whether $\zeta(2n+1)/\pi^{2n+1}$ is irrational. We do not know an unconditional
proof that $L_n\in\Q$ forces $\eta_n$ to be transcendental: with $Y_n\in\Q\pi$ and $\eta_n$
algebraic, the relation $\sin\eta_n=\tanh Y_n$ would be an algebraic relation between
$e^{i\eta_n}$ and $e^{\pi}$, and excluding it is beyond the theorems of Lemma~\ref{lem:tools} and
Nesterenko's theorem on $\pi$ and $e^{\pi}$ \cite{Nesterenko96}. Likewise, the transcendence of $\gd(\frac{\pi}{2})$ is
not known unconditionally: $\frac{\pi}{2}$ is transcendental and $e^{\pi/2}$ is transcendental
by Lemma~\ref{lem:tools}(c), so neither Theorem~\ref{thm:gd-x-alg} nor
Theorem~\ref{thm:gd-trig-alg} applies.

Items~(2) and~(3) become unconditional if Schanuel's conjecture is, as claimed in
\cite{OAISchanuel}. If \cite{OAIzeta} is accepted, $\zeta(2n+1)$ is transcendental over $\Q(\pi)$,
so item~(1) holds through its second alternative and the hypothesis $L_n\in\Q$ in item~(2) never
occurs; whether $\eta_n$ is transcendental remains open.
\end{remark}

\subsection{Equivalent formulations of the irrationality of $L_n$}\label{subsec:Ln-equiv}

The question whether $\zeta(2n+1)$ and $\beta(2n+1)=L(2n+1,\chi_{-4})$ are linearly independent over $\Q$
is open unconditionally for every $n\ge1$; for $n=1$ it asks whether $\zeta(3)/\pi^3$ is irrational
\cite{Lai134}. The claimed proof \cite{OAIzeta} would answer it for every $n$, and in a much
stronger form (Proposition~\ref{prop:claimed}). This
subsection collects equivalent forms of it, relates them to the integral representations of
Talla Waffo \cite{TallaWaffo}, and records what can and cannot be said at present.

\begin{proposition}\label{prop:Ln-equiv}
For $n\ge1$ the following are equivalent:
\begin{enumerate}
  \item[(i)] $L_n=\lambda(2n+1)/\pi^{2n+1}$ is irrational;
  \item[(ii)] $\zeta(2n+1)$ and $\beta(2n+1)$ are linearly independent over $\Q$;
  \item[(iii)] $\zeta(2n+1)/\pi^{2n+1}\notin\Q$;
  \item[(iv)] $Y_n=g(\eta_n)\notin\Q\pi$;
  \item[(v)] $\eta_n\notin\gd(\Q\pi\cap(0,\infty))$.
\end{enumerate}
The set $\gd(\Q\pi\cap(0,\infty))$ in (v) is countable and dense in $(0,\frac{\pi}{2})$.
\end{proposition}

\begin{proof}
By \eqref{eq:beta-odd}, $\beta(2n+1)=c_n\pi^{2n+1}$ with $c_n\in\Q^\times$, and
$\lambda(2n+1)=(1-2^{-2n-1})\zeta(2n+1)$. Hence
\[
  L_n=\frac{(1-2^{-2n-1})\,|E_{2n}|}{4^{n+1}(2n)!}\cdot\frac{\zeta(2n+1)}{\beta(2n+1)},
  \qquad L_1=\frac{7}{256}\,\frac{\zeta(3)}{\beta(3)}=\frac78\,\frac{\zeta(3)}{\pi^3},
\]
so (i), (iii) and $\zeta(2n+1)/\beta(2n+1)\notin\Q$ are equivalent. Both numbers in (ii) are nonzero, so (ii)
is equivalent to the irrationality of their ratio. By Proposition~\ref{prop:eta},
$Y_n=\frac{\pi}{2}L_n/c_n$ with $c_n\in\Q^\times$, which gives (iv); and (v) is (iv) read through the
bijection $\gd:(0,\infty)\to(0,\frac{\pi}{2})$. The last sentence holds because $\gd$ is a homeomorphism.
\end{proof}

\subsubsection*{The kernels $g$ and $1/g$}

Talla Waffo \cite{TallaWaffo} expresses the numbers $\zeta(2p+1)/\pi^{2p}$ through integrals with the
kernels $1/\operatorname{arctanh}x$ on $(0,1)$ and $1/\ln\tan x$ on $(0,\frac{\pi}{4})$. After a change of
variables, both are the reciprocal of our kernel $g=\gd^{-1}$ (Lemma~\ref{lem:TW-dictionary}).

\begin{lemma}\label{lem:TW-dictionary}
For integrable $f$ on $(0,1)$ and $\varphi$ on $(0,\frac{\pi}{4})$,
\[
  \int_0^1\frac{x\,f(x)}{\operatorname{arctanh}x}\,dx=\int_0^{\pi/2}\frac{\sin t\cos t\,f(\sin t)}{g(t)}\,dt,
  \qquad
  \int_0^{\pi/4}\frac{\varphi(x)}{\ln\tan x}\,dx=-\frac12\int_0^{\pi/2}\frac{\varphi(\frac{\pi}{4}-\frac{t}{2})}{g(t)}\,dt .
\]
\end{lemma}

\begin{proof}
For $x=\sin t$ one has $\operatorname{arctanh}(\sin t)=g(t)$, since $\sin t=\tanh g(t)$ by \eqref{eq:gd-dictionary}, and $dx=\cos t\,dt$. For
$x=\frac{\pi}{4}-\frac{t}{2}$ one has $\ln\tan x=-\log\tan(\frac{\pi}{4}+\frac{t}{2})=-g(t)$ and $dx=-\frac12dt$.
\end{proof}

Thus Talla Waffo's integrals are moments of $1/g$, while $C_r$, $\Lambda_r$ and $I_n$ are moments of $g$.
Both families lie in the $\Q$-vector space spanned by $\zeta(3)/\pi^2,\dots,\zeta(2n+1)/\pi^{2n}$: on our side by
\eqref{eq:Lambda} and Proposition~\ref{prop:eta}, on his side by the formulas of \cite[\S\S2,4]{TallaWaffo}. In
particular, he gives polynomials $\Lambda^{\mathrm{TW}}_n\in\Q[x]$ of degree $2n-2$ with
\[
  \frac{\zeta(2n+1)}{\pi^{2n}}=\int_0^1\frac{x\,\Lambda^{\mathrm{TW}}_n(x)}{\operatorname{arctanh}x}\,dx,
  \qquad
  \Lambda^{\mathrm{TW}}_1=\frac17,\quad \Lambda^{\mathrm{TW}}_2=-\frac{x^2}{31}+\frac{2}{93},
\]
and \cite[\S2]{TallaWaffo}
\[
  \int_0^{\pi/4}\frac{\sin4x}{\ln\tan x}\,dx=-\frac{7\zeta(3)}{\pi^2},\qquad
  \int_0^{\pi/4}\frac{\sin8x}{\ln\tan x}\,dx=-\frac{14\zeta(3)}{3\pi^2}+\frac{124\zeta(5)}{\pi^4}.
\]
Some steps in
\cite{TallaWaffo} interchange limits under regularization assumptions that are not justified there; we
have checked the four identities just quoted numerically to at least $10$ digits. By
Lemma~\ref{lem:TW-dictionary} and Proposition~\ref{prop:eta},
\begin{equation}\label{eq:Y-two-sides}
  Y_n=\frac{1}{\beta(2n+1)}\int_0^{\pi/2}\bigl(-P_{2n}'(t)\bigr)g(t)\,dt
     =\kappa_n\int_0^{\pi/2}\frac{\sin t\cos t\;\Lambda^{\mathrm{TW}}_n(\sin t)}{g(t)}\,dt .
\end{equation}
For $n=1$ this reads
\[
  \Lambda_1=Y_1=\frac{14\zeta(3)}{\pi^2}=\int_0^{\pi/2}\frac{8}{\pi^2}\,t\,g(t)\,dt=\int_0^{\pi/2}\frac{\sin2t}{g(t)}\,dt ,
\]
and the last integral is $-2\int_0^{\pi/4}\frac{\sin4x}{\ln\tan x}\,dx$ by Lemma~\ref{lem:TW-dictionary}.

\begin{remark}[A reciprocal mean value point]
The weight $\sin t\cos t$ in \eqref{eq:Y-two-sides} is positive for $n=1$, and $1/g$ is continuous and
decreasing on $(0,\frac{\pi}{2})$, with $\sin t\cos t/g(t)$ bounded near $0$. The weighted mean value theorem
(Lemma~\ref{lem:wmvt}, applied to the increasing function $-1/g$) gives a unique $\theta_1$ with
$\int_0^{\pi/2}\frac{\sin t\cos t}{g(t)}\,dt=\frac{1}{2g(\theta_1)}$, that is,
\[
  g(\theta_1)\,g(\xi_1)=1,\qquad \theta_1=\gd\Bigl(\frac{\pi^2}{14\zeta(3)}\Bigr)=0.5554820177\ldots .
\]
For $n\ge2$ the polynomial $\Lambda^{\mathrm{TW}}_n$ changes sign on $(0,1)$ ($\Lambda^{\mathrm{TW}}_2$ at
$x=\sqrt{2/3}$), so the mean value argument is available only on the $g$-side, through $\eta_n$. The
dictionary is exact, but it gives no new arithmetic information: by Theorem~\ref{thm:gd-x-alg}, the pair
$(\theta_1,1/\Lambda_1)$ obeys the same dichotomy as $(\xi_1,\Lambda_1)$.
\end{remark}

\subsubsection*{Talla Waffo's span conjecture}

Write $I^{\mathrm{TW}}_p=\int_0^{\pi/4}\frac{\sin4px}{\ln\tan x}\,dx$. By \cite[\S2]{TallaWaffo},
$I^{\mathrm{TW}}_p=\sum_{k=1}^{p}C_{k,p}\,\zeta(2k+1)/\pi^{2k}$ with $C_{k,p}\in\Q$ and $C_{p,p}\neq0$. Talla Waffo
conjectures that $\pi\notin\operatorname{span}_\Q\{I^{\mathrm{TW}}_1,I^{\mathrm{TW}}_2,\dots\}$ \cite[\S4]{TallaWaffo}.

\begin{proposition}\label{prop:TW-span}
Assuming the triangular form just stated, Talla Waffo's conjecture is equivalent to
\[
  1\notin\operatorname{span}_\Q\{L_1,L_2,L_3,\dots\}.
\]
Hence it implies that every $L_n$ is irrational, and it is implied by the linear
independence of the numbers $1,L_1,L_2,\dots$ over $\Q$.
\end{proposition}

\begin{proof}
Since the matrix $(C_{k,p})$ is triangular with nonzero diagonal, for every $N$
\[
  \operatorname{span}_\Q\{I^{\mathrm{TW}}_1,\dots,I^{\mathrm{TW}}_N\}
  =\operatorname{span}_\Q\Bigl\{\frac{\zeta(2k+1)}{\pi^{2k}}:1\le k\le N\Bigr\}
  =\pi\cdot\operatorname{span}_\Q\{L_1,\dots,L_N\},
\]
because $\zeta(2k+1)/\pi^{2k+1}$ is a nonzero rational multiple of $L_k$. So $\pi$ lies in the left side if and
only if $1\in\operatorname{span}_\Q\{L_1,\dots,L_N\}$. If $L_n=a/b\in\Q$, then $1=\frac{b}{a}L_n$; and a relation
$1=\sum a_kL_k$ is a nontrivial linear relation among $1,L_1,L_2,\dots$.
\end{proof}

The conjecture thus lies between ``each $L_n$ is irrational'' and ``$1,L_1,L_2,\dots$ are linearly
independent'': it does not exclude relations $\sum a_kL_k=0$ without a constant term. If \cite{OAIzeta} is
accepted, the numbers $\pi,L_1,L_2,\dots$ are algebraically independent, so $1,L_1,L_2,\dots$
are linearly independent over $\Q$ and Talla Waffo's conjecture holds
(Proposition~\ref{prop:claimed}). Talla Waffo also
derives, formally, the identity
\[
  \frac{\pi}{4}=-2\sum_{k\ge0}\frac{1}{2k+1}\int_0^{\pi/4}\frac{\cos((4k+2)x)}{\ln\tan x}\,dx
\]
by dividing the Fourier series of $\ln\tan x$ by its own sum \cite[\S4]{TallaWaffo}. Even if it is true, an
infinite convergent series equal to $\pi$ is compatible with every statement about finite spans, so it
gives no evidence for the conjecture either way.

\subsubsection*{A numerical bound}

\begin{remark}[No relation of small height]\label{rem:Ln-cf}
We computed $\zeta(3)$ to $600$ digits from
\[
  \zeta(3)=\frac52\sum_{k\ge1}\frac{(-1)^{k+1}}{k^3\binom{2k}{k}}
\]
and $\pi$ from Machin's formula, in exact rational arithmetic, and expanded $x=\zeta(3)/\pi^3$ in a continued
fraction. The expansion is reliable as long as the square of the convergent denominator stays below
$10^{580}$, which holds through $573$ partial quotients; it begins
\[
  \frac{\zeta(3)}{\pi^3}=[0;25,1,3,1,6,3,1,1,2,1,10,3,2,1,19,3,2,1,1,\dots],
\]
and the largest of the $573$ quotients is $364$, in line with the Gauss--Kuzmin statistics of a generic real
number. The denominator of the last reliable convergent is about $10^{290.1}$. Since a rational number
$p/q$ with $q$ below that denominator would appear as a convergent and end the expansion, it follows
(numerically) that
\[
  \frac{\zeta(3)}{\pi^3}=\frac pq\ \Longrightarrow\ q>10^{290},
  \qquad\text{equivalently}\qquad a\,\zeta(3)=b\,\pi^3\ \text{has no solution with }0<|a|\le10^{290}.
\]
Since $L_1=\frac78\zeta(3)/\pi^3$, a representation $L_1=p/q$ would require $q>10^{289}$. This is
experimental evidence, not a proof; more digits raise the bound proportionally. Conditionally on
\cite{OAIzeta}, $\zeta(3)/\pi^3$ is not only irrational but transcendental (Remark~\ref{rem:dichotomy-status}).
\end{remark}

\subsubsection*{What would be needed}

\begin{remark}\label{rem:Ln-route}
This remark concerns a proof of the irrationality of $L_1$ by Diophantine approximation, which
would not depend on \cite{OAIzeta}. The natural route follows Lai \cite{Lai134}, who combined Fauzan's
Hankel-determinant method \cite{Fauzan} with the simultaneous approximations of Zudilin \cite{Zudilin07} and
Dauguet--Zudilin \cite{DauguetZudilin} to prove that $1$, $\zeta(3)$, $\zeta(4)$ are linearly independent over $\Q$. Replacing
$\zeta(4)=\pi^4/90$ by $\beta(3)=\pi^3/32$, the target is
\[
  1,\ \zeta(3),\ \beta(3)=L(3,\chi_{-4})\ \text{are linearly independent over }\Q,
\]
which implies that $L_1$ is irrational. Two ingredients are missing.
\begin{enumerate}
  \item \emph{Simultaneous rational approximations to $\zeta(3)$ and $\beta(3)$} with good decay and
        denominator control. Natural sources are polylogarithms at $i$, since
        $\operatorname{Li}_3(i)=-\frac{3}{32}\zeta(3)+i\,\beta(3)$, and hypergeometric series twisted by $\chi_{-4}$ as in
        Rivoal--Zudilin \cite{RivoalZudilin03}; no construction of the required quality is known.
  \item \emph{A single-variable reduction.} Fauzan's method uses linear forms in $1$ and one unknown.
        Forms coming from the constructions above contain a rational constant as well as $\zeta(3)$ and
        $\beta(3)$, so a small value of one integer polynomial in $(\zeta(3),\beta(3))$ gives no contradiction
        with $\zeta(3)\in\Q\beta(3)$, because $\beta(3)$ is transcendental. One needs either forms
        $a\,\zeta(3)+b\,\beta(3)$ without a constant term, or Lai's simultaneous framework.
\end{enumerate}
We tested the most direct $\chi_{-4}$-analogue of Fauzan's construction numerically: the positive weight
$w(y)=y^3f''(y)$, $f(y)=1/(e^{2\pi y}-1)$, on $(0,\infty)$, for which
\[
  \int_0^\infty y^{2e}w(y)\,dy=\frac{2e+3}{2}\,|B_{2e+2}|,\qquad
  \int_0^\infty\frac{w(y)}{y^2+a^2}\,dy=a^2\zeta(3,a)-\frac{1}{2a}-\frac12,
\]
with poles at $a\in\frac14+\frac12\Z_{\ge0}$, so that $\zeta(3,\frac14)=28\zeta(3)+32\beta(3)$ and
$\zeta(3,\frac34)=28\zeta(3)-32\beta(3)$ enter. For Hankel matrices of size $h\le18$ built as in
\cite[(2.4)]{Fauzan}, the primitive integer polynomial $P_h$ obtained from the determinant satisfies
$\log P_h(\zeta(3),\beta(3))/h^2\approx+0.3$ to $+0.6$, increasing with $h$: the arithmetic cost exceeds the
analytic decay. With integer poles (entries in $\Q+\Q\zeta(3)$ only) the same computation gives
$\approx-1.16$ at $h=26$, as Fauzan's method requires. So the direct analogue fails, and the
missing approximations are not supplied by the secant kernel, by Proposition~\ref{prop:eta} or by
\cite{TallaWaffo}. What the mean value points do contribute is of transcendence type
(Theorem~\ref{thm:eta-arith}).
\end{remark}

%% file: sec9_conj.tex
\section{What the conjectures do and do not give}\label{sec:conj}

This section collects the conditional results and explains which conjecture each one
needs. Results without a conjecture in their statement are unconditional; so are all the
results of Part~I \cite{WeiI} on the cyclotomic approximants (one of whose proofs includes a
short finite computation).

\subsection{Schanuel's conjecture}
Schanuel's conjecture (Conjecture~\ref{conj:schanuel}) concerns numbers of the form $z$ and
$e^{z}$. It applies to Gudermann pairs because $x$, $y$, $e^{ix}$ and $e^{2y}$ are tied by the
single relation \eqref{eq:gd-uv}, and to $\pi$ through $e^{i\pi}=-1$. Under Schanuel's
conjecture we have proved:
\begin{enumerate}
  \item if $x$ is algebraic, then $\pi$, $\gd^{-1}(x)$ and $\sec x+\tan x$ are algebraically
        independent (Proposition~\ref{prop:case3});
  \item the complete classification of Table~\ref{tab:gd-pair}
        (Theorem~\ref{thm:schanuel-class});
  \item in particular, if $C_r$ is algebraic over $\Q(\pi)$, then $\xi_r$ is transcendental;
  \item the mean value point of $\gd^{-1}$ on $[q_1\pi,q_2\pi]$ is transcendental
        (Proposition~\ref{prop:gd-mvt}), and $\gd(\pi)$, $\gd(e)$ are transcendental.
\end{enumerate}

Schanuel's conjecture is not known to imply the transcendence of $\zeta(3)$, because no
expression of $\zeta(3)$ in terms of exponentials and logarithms of algebraic numbers is
known. Since $C_1=-\frac72\zeta(3)$, Schanuel's conjecture alone does not decide whether $C_1$, or
any $C_r$, is transcendental. Statements to the contrary would require an additional
argument connecting odd zeta values to exponentials. The claimed proof \cite{OAIzeta} supplies
the transcendence of the $C_r$ by a different route, through mixed Tate motives, and not through
Schanuel's conjecture.

\subsection{The period conjecture}

\begin{proposition}\label{prop:period-Cr}
Assume Conjecture~\ref{conj:period}. Then for every $R\ge1$ the numbers $\pi,C_1,\dots,C_R$ are
algebraically independent. In particular every $C_r$ and every
$\Lambda_r=\gd^{-1}(\xi_r)$ is transcendental, and in fact transcendental over $\Q(\pi)$.
\end{proposition}

\begin{proof}
By Corollary~\ref{cor:module}, $\Q(\pi,C_1,\dots,C_R)=\Q(\pi,\zeta(3),\dots,\zeta(2R+1))$, which has
transcendence degree $R+1$ under Conjecture~\ref{conj:period}. Hence its $R+1$ generators
$\pi,C_1,\dots,C_R$ are algebraically independent. Then
$\Lambda_r=-(\frac{2}{\pi})^{2r}C_r$ is transcendental over $\Q(\pi)$.
\end{proof}

\begin{corollary}\label{cor:period-xi}
Assume Conjecture~\ref{conj:period}. Then the pair $(\xi_r,\Lambda_r)$ lies in Case~4 or Case~8
of Table~\ref{tab:gd-pair}. If in addition Schanuel's conjecture holds, then
Theorem~\ref{thm:schanuel-class}(3) applies, and the pair is in Case~8 if and only if $\xi_r$ is
transcendental.
\end{corollary}

\begin{proof}
By Proposition~\ref{prop:period-Cr}, $\Lambda_r\notin\Qbar$ and $C_r\notin\Qbar$, which excludes
Cases~6 and~7 (and Cases~1, 2, 3, 5, which require $y$ or $z_r$ to be algebraic).
\end{proof}

\begin{remark}\label{rem:xi-open}
Even both conjectures together do not obviously decide whether $\xi_r$ is algebraic: if
$\xi_r$ were algebraic, Schanuel's conjecture would give the algebraic independence of
$\pi$, $\Lambda_r$ and $e^{\Lambda_r}$, which is consistent with Conjecture~\ref{conj:period}. To exclude
this possibility, one needs a conjecture that treats periods and exponentials of periods together, such
as Andr\'e's generalized period conjecture \cite{Andre}. We do not pursue this. The
situation is unchanged if the claimed proofs \cite{OAISchanuel,OAIzeta} are accepted, since they
give exactly these two conjectures.
\end{remark}

\subsection{Dropping $\pi$: algebraic independence of the odd zeta values alone}\label{subsec:drop-pi}

Conjecture~\ref{conj:period} gives, among other things, two separate facts: the odd zeta values
$\zeta(3),\dots,\zeta(2R+1)$ are algebraically independent, and $\pi$ is algebraically independent
of them. We now assume only the first and record what remains of
Proposition~\ref{prop:period-Cr} and Corollary~\ref{cor:period-xi}.

A statement over $\Q(\pi)$ is stronger than the same statement over $\Q$: a polynomial relation
with rational coefficients is also one with coefficients in $\Q(\pi)$. So transcendence, algebraic
independence or linear independence over $\Q(\pi)$ implies the same over $\Q$, while the
converse fails ($\zeta(2)=\pi^2/6$ is transcendental over $\Q$ but algebraic over $\Q(\pi)$). By
Corollary~\ref{cor:module} and Remark~\ref{rem:role-of-pi}, the families $C_1,\dots,C_R$ and
$\zeta(3),\dots,\zeta(2R+1)$ are algebraically (or linearly) independent over $\Q(\pi)$ together;
over $\Q$ alone no exact transfer is available.

\begin{proposition}\label{prop:weak-Cr}
Let $R\ge1$ and assume only that $\zeta(3),\dots,\zeta(2R+1)$ are algebraically independent over
$\Q$. Then:
\begin{enumerate}
  \item $\operatorname{trdeg}_\Q\Q(C_1,\dots,C_R)\ge R-1$ and
        $\operatorname{trdeg}_\Q\Q(\Lambda_1,\dots,\Lambda_R)\ge R-1$;
  \item $C_1=-\frac72\zeta(3)$ is transcendental; at most one of $C_2,\dots,C_R$ is algebraic, and at
        most one of $\Lambda_1,\dots,\Lambda_R$ is algebraic;
  \item if some $C_r$ with $r\ge2$, or some $\Lambda_s$, is algebraic, then $\pi$ is algebraic over
        $\Q(\zeta(3),\dots,\zeta(2R+1))$;
  \item the conclusion of Proposition~\ref{prop:period-Cr} holds for this $R$ (that is,
        $\pi,C_1,\dots,C_R$ are algebraically independent) if and only if $\pi$ is transcendental
        over $\Q(\zeta(3),\dots,\zeta(2R+1))$.
\end{enumerate}
\end{proposition}

\begin{proof}
Put $K=\Q(\pi,C_1,\dots,C_R)$. By Corollary~\ref{cor:module},
$K=\Q(\pi,\zeta(3),\dots,\zeta(2R+1))$, and since $\Lambda_r=-(\frac{2}{\pi})^{2r}C_r$, also
$K=\Q(\pi,\Lambda_1,\dots,\Lambda_R)$. The hypothesis gives $\operatorname{trdeg}K\ge R$.

(1) $K$ is obtained from $\Q(C_1,\dots,C_R)$ by adjoining the single element $\pi$, which raises
the transcendence degree by at most $1$; hence $\operatorname{trdeg}\Q(C_1,\dots,C_R)\ge R-1$. The
same argument applies to the $\Lambda_r$.

(2) $C_1$ is a nonzero rational multiple of $\zeta(3)$, which is transcendental by hypothesis. If
two of the $C_r$ were algebraic, the remaining $R-2$ would generate $\Q(C_1,\dots,C_R)$ up to an
algebraic extension, so its transcendence degree would be at most $R-2$, contradicting (1). The
same holds for the $\Lambda_r$.

(3) By Theorem~\ref{thm:Cr-inverse}, $C_r=\sum_{j=1}^{r}m_{rj}\pi^{2(r-j)}\zeta(2j+1)$ with
$m_{rj}\in\Q$ and $m_{r1}\ne0$. If $C_r=a\in\Qbar$ with $r\ge2$, then $\pi$ is a root of
$F(X)=\sum_{j}m_{rj}X^{2(r-j)}\zeta(2j+1)-a$, a polynomial of degree $2(r-1)\ge2$ whose leading
coefficient $m_{r1}\zeta(3)$ is nonzero; its coefficients lie in $\Qbar(\zeta(3),\dots,\zeta(2R+1))$,
so $\pi$ is algebraic over $\Q(\zeta(3),\dots,\zeta(2R+1))$. If $\Lambda_s=b\in\Qbar$, then
$C_s=-(\frac{\pi}{2})^{2s}b$, and $\pi$ is a root of
$\sum_{j}m_{sj}X^{2(s-j)}\zeta(2j+1)+b\,(X/2)^{2s}$, whose $X^{2s}$ coefficient $b/4^{s}$ is
nonzero if $b\ne0$; and $b=0$ is impossible because $\Lambda_s\ne0$.

(4) $\pi,C_1,\dots,C_R$ are $R+1$ generators of $K$, so they are algebraically independent if and
only if $\operatorname{trdeg}K=R+1$. Since $\zeta(3),\dots,\zeta(2R+1)$ are independent, this
happens exactly when $\pi$ is transcendental over $\Q(\zeta(3),\dots,\zeta(2R+1))$.
\end{proof}

The following table compares the two hypotheses.
\begin{center}
\renewcommand{\arraystretch}{1.25}
\small
\begin{tabularx}{\textwidth}{>{\raggedright\arraybackslash}p{5.6cm}
                               >{\raggedright\arraybackslash}X}
\toprule
Under Conjecture~\ref{conj:period} (Proposition~\ref{prop:period-Cr}) &
  Under ``$\zeta(3),\dots,\zeta(2R+1)$ algebraically independent'' only
  (Proposition~\ref{prop:weak-Cr})\\
\midrule
$\pi,C_1,\dots,C_R$ algebraically independent &
  $\operatorname{trdeg}_\Q\Q(C_1,\dots,C_R)\ge R-1$\\
every $C_r$ transcendental &
  $C_1$ transcendental; at most one of $C_2,\dots,C_R$ algebraic\\
every $\Lambda_r=\gd^{-1}(\xi_r)$ transcendental &
  at most one $\Lambda_r$ algebraic (possibly $\Lambda_1=14\zeta(3)/\pi^2$)\\
$C_r$ and $\Lambda_r$ transcendental over $\Q(\pi)$ & lost\\
Corollary~\ref{cor:period-xi}: $(\xi_r,\Lambda_r)$ in Case~4 or~8 of Table~\ref{tab:gd-pair}, for
  every $r$ &
  holds for every $r$ except at most two (one with $C_r$ algebraic, one with $\Lambda_r$
  algebraic)\\
$L_n=\lambda(2n+1)/\pi^{2n+1}$ transcendental, in particular irrational &
  lost: $L_n$ could even be rational\\
\bottomrule
\end{tabularx}
\end{center}

\begin{remark}\label{rem:drop-pi}
All exceptions in Proposition~\ref{prop:weak-Cr} have one source: by item~(3), each of them
forces $\pi$ to be algebraic over $\Q(\zeta(3),\dots,\zeta(2R+1))$, and by item~(4) the full
Proposition~\ref{prop:period-Cr} returns as soon as this is excluded. So, beyond the algebraic
independence of the odd zeta values, Conjecture~\ref{conj:period} contributes exactly the
independence of $\pi$ from them. That ingredient is also what decides the statements over $\Q(\pi)$
and the arithmetic of $L_n$ (Subsection~\ref{subsec:Ln-equiv}): for instance, if
$\zeta(2n+1)$ is transcendental over $\Q(\pi)$, then $L_n$ is transcendental, whereas
transcendence of $\zeta(2n+1)$ over $\Q$ alone leaves $\zeta(2n+1)\in\Q\,\pi^{2n+1}$ open. For
the linear analogue, $C_1,C_2$ are linearly dependent over $\Q$ if and only if
$\zeta(5)/\zeta(3)-\frac{7\pi^2}{62}\in\Q$ (Corollary~\ref{cor:Cr-small}); this is compatible with
the linear independence of $\zeta(3),\zeta(5)$ over $\Q$, so linear independence does not
transfer over $\Q$ in either direction.
\end{remark}

\subsection{Consequences of the claimed proofs}\label{subsec:claimed}

In this subsection we assume the main theorems of \cite{OAISchanuel} and \cite{OAIzeta}; see
Remark~\ref{rem:status} for their status. Nothing else in the paper depends on them.

\begin{proposition}\label{prop:claimed}
Assume Schanuel's conjecture and the algebraic independence of the numbers
$\pi,\zeta(3),\zeta(5),\dots$ over $\Q$, as claimed in \cite{OAISchanuel} and \cite{OAIzeta} (part~(1) uses only the latter). Then:
\begin{enumerate}
  \item $\pi,C_1,C_2,\dots$ are algebraically independent, and every $C_r$ and every
        $\Lambda_r=\gd^{-1}(\xi_r)$ is transcendental over $\Q(\pi)$; in particular
        $1,C_1,\dots,C_R$ are linearly independent over $\Q$ for every $R$, and
        $C_2/C_1=\frac32\pi^2-\frac{93}{7}\zeta(5)/\zeta(3)$ is transcendental;
  \item $\pi,L_1,L_2,\dots$ are algebraically independent, where
        $L_n=\lambda(2n+1)/\pi^{2n+1}$. In particular every $L_n$ and every
        $\zeta(2n+1)/\pi^{2n+1}$ is transcendental, the numbers $1,L_1,L_2,\dots$ are linearly
        independent over $\Q$, and Talla Waffo's conjecture holds (Proposition~\ref{prop:TW-span});
  \item the classification of Theorem~\ref{thm:schanuel-class} holds; the pair $(\xi_r,\Lambda_r)$
        lies in Case~8 if $\xi_r$ is transcendental and in Case~4 otherwise, and the same holds
        for $(\eta_n,Y_n)$ with $\eta_n$ in place of $\xi_r$;
  \item Proposition~\ref{prop:gd-mvt}(3), Example~\ref{ex:schanuel-pi-e} and
        Theorem~\ref{thm:eta-arith}(2)--(3) hold; in particular $\gd(\pi)$, $\gd(e)$ and
        $\gd(\frac{\pi}{2})$ are transcendental.
\end{enumerate}
\end{proposition}

\begin{proof}
(1) The first statement is Proposition~\ref{prop:period-Cr}. Algebraically independent numbers
are linearly independent over $\Q$ together with $1$, and $C_2/C_1\in\overline{\Q}$ would be a
nontrivial algebraic relation between $C_1$ and $C_2$. (2) Since
$L_n=(1-2^{-2n-1})\zeta(2n+1)/\pi^{2n+1}$, the fields $\Q(\pi,L_1,\dots,L_R)$ and
$\Q(\pi,\zeta(3),\dots,\zeta(2R+1))$ coincide, so the $R+1$ generators $\pi,L_1,\dots,L_R$ are
algebraically independent for every $R$. Talla Waffo's conjecture then follows from
Proposition~\ref{prop:TW-span}. (3) The first two statements are Theorem~\ref{thm:schanuel-class}
and Corollary~\ref{cor:period-xi}. For $(\eta_n,Y_n)$, $Y_n=\kappa_n\zeta(2n+1)/\pi^{2n}$ is
transcendental over $\Q(\pi)$ by the hypothesis, so $Y_n$ lies neither in $\Qbar$ nor in
$\Qbar\,\pi^{-2r}$ for any $r$; this excludes Cases~6 and~7 of Theorem~\ref{thm:schanuel-class}.
(4) These statements assume only Schanuel's conjecture.
\end{proof}

\begin{remark}[The constants $C_r$ as motivic periods]\label{rem:Cr-motivic}
Part~(1) uses only the statement of \cite{OAIzeta}, through Theorem~\ref{thm:Cr-inverse} and
Corollary~\ref{cor:module}; no part of its method is needed. In Brown's language it reads as
follows. Replacing $\pi^2$ by $6\zeta^{\mathfrak m}(2)$ and each $\zeta(2j+1)$ by
$\zeta^{\mathfrak m}(2j+1)$ in Theorem~\ref{thm:Cr-inverse} defines elements $C_r^{\mathfrak m}$
of the algebra of motivic multiple zeta values with $\operatorname{per}(C_r^{\mathfrak m})=C_r$
(Remark~\ref{rem:status}). Thus the $C_r$ are periods of mixed Tate motives over $\Z$. This is not
visible from their definition: after the substitution $t=\frac{\pi}{2}-x$ the integrals
$\int_0^{\pi/2}x^k\,dx/\sin x$ ($k\ge1$) that make up $C_r$ involve the values $\beta(2m)$, which
are periods of level~$4$, and these contributions cancel only in the combination
(Remark~\ref{rem:classical}). A proof that started from the defining integrals of $C_r$ would
therefore need a level-$4$ analogue of \cite{OAIzeta}, which is not available.
\end{remark}

\begin{remark}[What the claimed proofs leave open]
Proposition~\ref{prop:claimed} decides every question in this paper that concerns the numbers
$\pi$, $\zeta(2n+1)$, $C_r$, $\Lambda_r$ and $L_n$ alone. It does not decide whether the points
$\xi_r$ and $\eta_n$ are algebraic (Remark~\ref{rem:xi-open}), and it says nothing about
$\gd(4G/\pi)$ or about the values $\beta(2n)$, which are periods of level $4$ outside the scope
of \cite{OAIzeta}. It also says nothing about constants outside the algebra of multiple zeta values, such as $e$, $\log 2$ and Euler's constant $\gamma$; the last enters the asymptotics of $\xi_r$ in Proposition~\ref{prop:xi-asymp}. The claimed results give no
Diophantine information: they say nothing about irrationality measures of the odd zeta values or of
the $C_r$, about their Mahler classes, or about rational approximations to them, for which Ap\'ery-
or Fauzan-type constructions are still needed. They do show that the representations of this paper
cannot be replaced by closed forms in $\pi$ and lower odd zeta values, and they make the
coefficients in Theorems~\ref{thm:convolution} and~\ref{thm:Cr-inverse} unique: since
$\pi,C_1,C_2,\dots$ are algebraically independent, $\zeta(2n+1)$ has exactly one expression as a
$\Q[\pi^2]$-linear combination of $C_1,\dots,C_n$. Nor does Proposition~\ref{prop:claimed} affect the unconditional results: the formulas for $C_r$, the
non-elementarity theorem, and the dichotomies of Theorems~\ref{thm:xi-dichotomy}
and~\ref{thm:eta-arith}(1), which remain the strongest statements proved without the preprints.
\end{remark}

\subsection{Summary}

\begin{center}
\renewcommand{\arraystretch}{1.3}
\small
\begin{tabularx}{\textwidth}{>{\raggedright\arraybackslash}p{5.2cm}
                               >{\raggedright\arraybackslash}X}
\toprule
Statement & Status\\
\midrule
Integral representation; $C_r$ formulas; non-elementarity &
  unconditional (Sections~\ref{sec:intrep}--\ref{sec:nonelem})\\
Dichotomy for $\xi_r$; Cases 1, 2, 5 impossible; Cases 4, 6, 8 occur & unconditional\\
Case~3 empty; full classification; $C_r\in\overline{\Q(\pi)}\Rightarrow\xi_r\notin\Qbar$ &
  Schanuel's conjecture (claimed proof \cite{OAISchanuel})\\
$C_r$ transcendental; $\pi,C_1,\dots,C_R$ algebraically independent; $L_n$ transcendental;
  Talla Waffo's conjecture & period conjecture (claimed proof \cite{OAIzeta};
  Proposition~\ref{prop:claimed})\\
$C_1$ transcendental; at most one $C_r$ and one $\Lambda_r$ algebraic; full statement $\iff$
  $\pi$ transcendental over $\Q(\zeta(3),\dots,\zeta(2R+1))$ & algebraic independence of
  $\zeta(3),\dots,\zeta(2R+1)$ only (Proposition~\ref{prop:weak-Cr})\\
$\xi_r$, $\eta_n$ transcendental & open, even under both conjectures, hence even if
  \cite{OAISchanuel,OAIzeta} are accepted\\
\bottomrule
\end{tabularx}
\end{center}

%% file: sec_concl.tex
\section{Concluding remarks and open problems}\label{sec:concl}

The Euler--secant moment constants $C_r$ are a triangular change of coordinates for the
odd zeta values over $\Q[\pi^2]$, adapted to the secant kernel; their Mellin form leads
naturally to the mean value points $\xi_r$ and to the arithmetic of Gudermann pairs. The proofs
of Schanuel's conjecture and of the algebraic independence of $\pi,\zeta(3),\zeta(5),\dots$
claimed in December 2026 \cite{OAISchanuel,OAIzeta} would make the conditional results of
Sections~\ref{sec:gd} and~\ref{sec:conj} unconditional (Proposition~\ref{prop:claimed}), but they
leave the mean value points undecided. We list the questions that this work leaves open.

\begin{enumerate}[leftmargin=*]
  \item \textbf{The points $\xi_r$ and $\eta_n$.} Decide whether $\xi_r$ is algebraic for some
        $r$, or $\eta_n$ for some $n$. Unconditionally both alternatives of
        Theorem~\ref{thm:xi-dichotomy} are open; since $\zeta(3)/\pi^2$ is irrational, by a
        formalized proof \cite{Tang} (see also \cite{Lai134}), so is
        $\Lambda_1=\gd^{-1}(\xi_1)$. If \cite{OAIzeta} is accepted, $\Lambda_r$ is transcendental
        and the dichotomy is settled, but $\xi_r$ is not decided even under both conjectures
        (Remark~\ref{rem:xi-open}). Excluding Case~4 seems to require a statement about periods
        and their exponentials together, such as Andr\'e's generalized period conjecture
        \cite{Andre}.
  \item \textbf{Case 3 of Table~\ref{tab:gd-pair}.} This case is empty under Schanuel's
        conjecture (Proposition~\ref{prop:case3}), hence by the claimed proof
        \cite{OAISchanuel}. A direct proof that $\gd^{-1}(x)\,\pi^{2r}$ is transcendental for
        algebraic $x$, even for one value of $r$, would still be of interest.
  \item \textbf{Independent proofs.} Prove the irrationality of
        $L_1=\frac78\zeta(3)/\pi^3$ by Diophantine approximation (Remark~\ref{rem:Ln-route}),
        independently of \cite{OAIzeta}.
  \item \textbf{Linear independence.} By \eqref{eq:Lambda}, $\Lambda_r$ is a combination of
        $\zeta(3)/\pi^2,\dots,\zeta(2r+1)/\pi^{2r}$ with rational coefficients and nonzero last
        coefficient, so $\Lambda_1,\dots,\Lambda_R$ and $\zeta(3)/\pi^2,\dots,\zeta(2R+1)/\pi^{2R}$ span the
        same $\Q$-vector space. Lower bounds for its dimension, in the spirit of Ball--Rivoal,
        would be of interest.
  \item \textbf{Mean value points of $E$-functions.} Extend Theorem~\ref{thm:exp-poly} to
        intermediate and Rolle points of $E$-functions, such as the Bessel function $J_0$,
        using the Siegel--Shidlovskii theorem \cite{Beukers}, with the non-degeneracy
        condition expressed through functional relations.
\end{enumerate}

%% file: appA_numerics.tex
\section{Numerical data}\label{app:numerics}

Table~\ref{tab:numerics} lists the Euler--secant moment constants $C_r$, the values
$\Lambda_r=\gd^{-1}(\xi_r)=-(\frac{2}{\pi})^{2r}C_r$, the mean value points $\xi_r$, and the
three-term asymptotic approximation
$H_{2r}+\log\frac4\pi-\frac{\pi^2}{24(2r+1)(2r+2)}$ of $\Lambda_r$ from Proposition~\ref{prop:xi-asymp}.
The $C_r$ were computed by adaptive quadrature of the Mellin form and cross-checked
against Theorem~\ref{thm:Cr-inverse} and the series \eqref{eq:Cr-fast}; the closed form of
Theorem~\ref{thm:Cr-inverse} loses accuracy in double precision for $r\ge7$ because of
cancellation between its terms. The sixth column recovers the odd zeta values from the moment constants alone: the $C_k$ were
recomputed to $100$ digits from the series \eqref{eq:Cr-fast}, which involves only $\pi$ and the Euler numbers, and
Theorem~\ref{thm:Cr-inverse} was solved successively for $\lambda(3),\lambda(5),\dots,\lambda(2r+1)$, with
$\zeta(2r+1)=\lambda(2r+1)/(1-2^{-2r-1})$. All digits shown agree with the known values in the last column. The
recursion is numerically stable: starting from the $C_r$ rounded to the ten decimals shown, the
recovered values change by less than $2\cdot10^{-11}$.

\begin{table}[ht]
\centering
\caption{Euler--secant moment constants and mean value points.}\label{tab:numerics}
\footnotesize
\renewcommand{\arraystretch}{1.2}
\setlength{\tabcolsep}{4pt}
\begin{tabular}{rrrrrrr}
\toprule
& & & & & \multicolumn{2}{c}{$\zeta(2r+1)$}\\
\cmidrule(l){6-7}
$r$ & $C_r$ & $\Lambda_r=\gd^{-1}(\xi_r)$ & $\xi_r$ & asymptotic & from $C_1,\dots,C_r$ & actual\\
\midrule
1 & $-4.2071991611$ & $1.7051135953$ & $1.2112179623$ & $1.70729502$ & $1.2020569032$ & $1.2020569032$\\
2 & $-14.0679464202$ & $2.3107406130$ & $1.3730675377$ & $2.31119002$ & $1.0369277551$ & $1.0369277551$\\
3 & $-40.3193737066$ & $2.6840741860$ & $1.4344392305$ & $2.68422102$ & $1.0083492774$ & $1.0083492774$\\
4 & $-109.5180623399$ & $2.9547907797$ & $1.4667112823$ & $2.95485236$ & $1.0020083928$ & $1.0020083928$\\
5 & $-289.6675947043$ & $3.1673870942$ & $1.4866190816$ & $3.16741732$ & $1.0004941886$ & $1.0004941886$\\
6 & $-754.2404521285$ & $3.3424990833$ & $1.5001287337$ & $3.34251563$ & $1.0001227133$ & $1.0001227133$\\
7 & $-1943.9197137566$ & $3.4914035218$ & $1.5098989664$ & $3.49141333$ & $1.0000305882$ & $1.0000305882$\\
8 & $-4974.3892656947$ & $3.6209433896$ & $1.5172942490$ & $3.62094957$ & $1.0000076372$ & $1.0000076372$\\
\bottomrule
\end{tabular}
\end{table}

The identities of Corollary~\ref{cor:Cr-small} and Theorem~\ref{thm:intrep} for $n\le3$ hold
numerically to within $10^{-13}$.

%% file: appB_tools.tex
\section{Two auxiliary facts}\label{app:aux}

\subsection{The weighted mean value theorem for improper integrals}

\begin{lemma}\label{lem:wmvt}
Let $w>0$ be continuous on $(0,b)$ with $\int_0^bw<\infty$, and let $\phi$ be continuous and
strictly increasing on $[0,b)$ with $\int_0^bw\,\phi<\infty$. Then there is a unique
$\xi\in(0,b)$ with $\int_0^bw\,\phi=\phi(\xi)\int_0^bw$.
\end{lemma}

\begin{proof}
Let $M=\int_0^bw\phi\big/\int_0^bw$. Since $\phi(0)<\phi(t)$ for $t>0$ and $w>0$, $M>\phi(0)$. If
$M\ge\sup_{[0,b)}\phi$, then $\int_0^bw\,(\phi-M)<0$ because the integrand is negative,
contradicting the definition of $M$. Hence $\phi(0)<M<\sup\phi$, and by the intermediate value
theorem $\phi(\xi)=M$ for some $\xi\in(0,b)$, unique by strict monotonicity.
\end{proof}

Definition~\ref{def:xi} applies this with $b=\frac{\pi}{2}$, $w(t)=t^{2r-1}$ and $\phi=g$; the
condition $\int w\,g<\infty$ holds because $g(t)=\log\frac{2}{\pi/2-t}+O((\frac{\pi}{2}-t)^2)$.

\subsection{Endpoint behavior}
For $s=\frac{\pi}{2}-t\to0^+$:
\[
  \sec t=\frac1{\sin s}=\frac1s+\frac s6+O(s^3),\qquad
  g(t)=\log\cot\frac s2=\log\frac2s-\frac{s^2}{12}+O(s^4),
\]
and, for a polynomial $Q$ with $Q(\frac{\pi}{2})=0$,
$Q(t)\sec t=-Q'(\tfrac{\pi}{2})+O(s)$. In particular the integrands of $I_n$ and $C_r$ are
bounded on $[0,\frac{\pi}{2})$, with limits $\lambda(2n)$ and $-2r(\frac{\pi}{2})^{2r-1}$ at
$\frac{\pi}{2}$. By contrast, the two pieces of $C_r$ taken separately,
$\int_0^{\pi/2}t^{2r}\sec t\,dt$ and $(\frac{\pi}{2})^{2r}\int_0^{\pi/2}\sec t\,dt$, both diverge
logarithmically, since their integrands behave like $(\frac{\pi}{2})^{2r}/s$; only their
difference converges.

%% file: ack.tex
The second author expresses deep gratitude to Professor Thomas Dooling for his invaluable
discussions, insightful suggestions, and unwavering support during the early stages of this
work. The weekly discussions over several years before 2023 were instrumental in shaping this
research.

Parts of the exposition, several proofs in Section~\ref{sec:gd}, and the
numerical checks were prepared with the assistance of AI tools (Anthropic's Claude, ChatGPT,
DeepSeek). All statements, proofs and
computations were checked by the authors, who take full responsibility for the content.

%% file: Paper1_PartII.bbl
\begin{thebibliography}{99}

\bibitem{Andre}
Y.~Andr\'e, \emph{Une introduction aux motifs (motifs purs, motifs mixtes, p\'eriodes)},
Panoramas et Synth\`eses~17, Soci\'et\'e Math\'ematique de France, Paris, 2004.

\bibitem{Apery}
R.~Ap\'ery, Irrationalit\'e de $\zeta(2)$ et $\zeta(3)$, \emph{Ast\'erisque} \textbf{61}
(1979), 11--13.

\bibitem{Baker}
A.~Baker, \emph{Transcendental Number Theory}, Cambridge University Press, Cambridge, 1975.

\bibitem{BallRivoal}
K.~Ball and T.~Rivoal, Irrationalit\'e d'une infinit\'e de valeurs de la fonction z\^eta aux
entiers impairs, \emph{Invent. Math.} \textbf{146} (2001), 193--207.

\bibitem{BerndtII}
B.~C.~Berndt, \emph{Ramanujan's Notebooks, Part II}, Springer, New York, 1989.

\bibitem{BerndtStraub}
B.~C.~Berndt and A.~Straub, Ramanujan's formula for $\zeta(2n+1)$, in: \emph{Exploring the
Riemann Zeta Function}, Springer, Cham, 2017, 13--34.

\bibitem{Beukers79}
F.~Beukers, A note on the irrationality of $\zeta(2)$ and $\zeta(3)$, \emph{Bull. London
Math. Soc.} \textbf{11} (1979), 268--272.

\bibitem{Beukers}
F.~Beukers, A refined version of the Siegel--Shidlovskii theorem, \emph{Ann. of Math.}
\textbf{163} (2006), 369--379.

\bibitem{BBC}
J.~M.~Borwein, D.~M.~Bradley and R.~E.~Crandall, Computational strategies for the Riemann
zeta function, \emph{J. Comput. Appl. Math.} \textbf{121} (2000), 247--296.

\bibitem{Bronstein}
M.~Bronstein, \emph{Symbolic Integration I: Transcendental Functions}, 2nd ed., Springer,
Berlin, 2005.

\bibitem{Brown}
F.~Brown, Mixed Tate motives over $\mathbb{Z}$, \emph{Ann. of Math.} \textbf{175} (2012),
949--976.

\bibitem{Brown16}
F.~Brown, Irrationality proofs for zeta values, moduli spaces and dinner parties,
\emph{Mosc. J. Comb. Number Theory} \textbf{6} (2016), no.~2--3, 101--165.

\bibitem{CDT}
F.~Calegari, V.~Dimitrov and Y.~Tang, The linear independence of $1$, $\zeta(2)$, and
$L(2,\chi_{-3})$, preprint, arXiv:2408.15403, 2024.

\bibitem{CvijovicKlinowski}
D.~Cvijovi\'c and J.~Klinowski, New rapidly convergent series representations for
$\zeta(2n+1)$, \emph{Proc. Amer. Math. Soc.} \textbf{125} (1997), 1263--1271.

\bibitem{DauguetZudilin}
S.~Dauguet and W.~Zudilin, On simultaneous diophantine approximations to $\zeta(2)$ and
$\zeta(3)$, \emph{J. Number Theory} \textbf{145} (2014), 362--387.

\bibitem{Fauzan}
A.~Fauzan, $\zeta(5)$ is irrational, preprint, Zenodo, 2026, doi:10.5281/zenodo.22826419.

\bibitem{Fischler26}
S.~Fischler, Linear independence of odd zeta values using Siegel's lemma, \emph{J. Lond.
Math. Soc. (2)} \textbf{113} (2026), no.~4, e70535.

\bibitem{FLSZ}
S.~Fischler, L.~Lai, J.~Sprang and W.~Zudilin, Many more odd zeta values are irrational,
preprint, arXiv:2611.16156, 2026.

\bibitem{FSZ}
S.~Fischler, J.~Sprang and W.~Zudilin, Many odd zeta values are irrational, \emph{Compos.
Math.} \textbf{155} (2019), 938--952.

\bibitem{GomezDenizSarabia}
E.~G\'omez-D\'eniz and J.~M.~Sarabia, New representations of Catalan's constant, Ap\'ery's
constant and the Euler numbers obtained from the half hyperbolic secant distribution,
arXiv:2502.06340, 2025.


\bibitem{GR}
I.~S.~Gradshteyn and I.~M.~Ryzhik, \emph{Table of Integrals, Series, and Products}, 7th ed.,
Academic Press, Amsterdam, 2007.

\bibitem{Grosswald70}
E.~Grosswald, Die Werte der Riemannschen Zetafunktion an ungeraden Argumentstellen,
\emph{Nachr. Akad. Wiss. G\"ottingen Math.-Phys. Kl. II} (1970), 9--13.

\bibitem{Grosswald72}
E.~Grosswald, Comments on some formulae of Ramanujan, \emph{Acta Arith.} \textbf{21} (1972),
25--34.

\bibitem{GunMurtyRath}
S.~Gun, M.~R.~Murty and P.~Rath, Transcendental values of certain Eichler integrals,
\emph{Bull. London Math. Soc.} \textbf{43} (2011), 939--952.

\bibitem{HuberMS}
A.~Huber and S.~M\"uller-Stach, \emph{Periods and Nori Motives}, Ergebnisse der Mathematik
und ihrer Grenzgebiete~65, Springer, Cham, 2017.

\bibitem{AFPzeta5}
A.~R.~Hyman, The irrationality of $\zeta(5)$, \emph{Archive of Formal Proofs} (Isabelle/HOL),
October 2026, \url{https://isa-afp.org/entries/Zeta_5_Irrational.html}; see also the
Lean~4/Mathlib formalisations referenced there.

\bibitem{Katsurada}
M.~Katsurada, Rapidly convergent series representations for $\zeta(2n+1)$ and their
$\chi$-analogue, \emph{Acta Arith.} \textbf{90} (1999), 79--89.

\bibitem{KZ}
M.~Kontsevich and D.~Zagier, Periods, in: \emph{Mathematics Unlimited---2001 and Beyond},
Springer, Berlin, 2001, 771--808.

\bibitem{Lai26}
L.~Lai, A note on the number of irrational odd zeta values, II, \emph{J. Th\'eor. Nombres
Bordeaux} \textbf{38} (2026), no.~2, 469--487.

\bibitem{Lai134}
L.~Lai, The linear independence of $1$, $\zeta(3)$, and $\zeta(4)$, preprint,
arXiv:2610.06838, 2026.

\bibitem{LaiYu}
L.~Lai and P.~Yu, A note on the number of irrational odd zeta values, \emph{Compos. Math.}
\textbf{156} (2020), 1699--1717.

\bibitem{Lang}
S.~Lang, \emph{Introduction to Transcendental Numbers}, Addison-Wesley, Reading, MA, 1966.

\bibitem{Nesterenko}
Yu.~V.~Nesterenko, On the linear independence of numbers, \emph{Vestnik Moskov. Univ. Ser.
I Mat. Mekh.} (1985), no.~1, 46--49.


\bibitem{Nesterenko96}
Yu.~V.~Nesterenko, Modular functions and transcendence questions, \emph{Sb. Math.}
\textbf{187} (1996), no.~9, 1319--1348.

\bibitem{OAIzeta}
OpenAI, \emph{Algebraic independence of odd zeta values}, OpenAI Math Release preprint, edition of
December 11, 2026, \url{https://github.com/openai/math}.

\bibitem{OAImono}
OpenAI, \emph{Monodromy and algebraic relations among periods}, OpenAI Math Release preprint,
edition of December 11, 2026, \url{https://github.com/openai/math}.

\bibitem{OAISchanuel}
OpenAI, \emph{Schanuel's conjecture}, OpenAI Math Release preprint, edition of December 11, 2026,
\url{https://github.com/openai/math}.

\bibitem{Risch}
R.~H.~Risch, The problem of integration in finite terms, \emph{Trans. Amer. Math. Soc.}
\textbf{139} (1969), 167--189.

\bibitem{Rivoal}
T.~Rivoal, La fonction z\^eta de Riemann prend une infinit\'e de valeurs irrationnelles aux
entiers impairs, \emph{C. R. Acad. Sci. Paris S\'er. I Math.} \textbf{331} (2000), 267--270.

\bibitem{RivoalZudilin03}
T.~Rivoal and W.~Zudilin, Diophantine properties of numbers related to Catalan's
constant, \emph{Math. Ann.} \textbf{326} (2003), no.~4, 705--721.

\bibitem{Rosenlicht}
M.~Rosenlicht, Integration in finite terms, \emph{Amer. Math. Monthly} \textbf{79} (1972),
963--972.

\bibitem{Srivastava99}
H.~M.~Srivastava, Some rapidly converging series for $\zeta(2n+1)$, \emph{Proc. Amer. Math.
Soc.} \textbf{127} (1999), 385--396.

\bibitem{SrivastavaChoi}
H.~M.~Srivastava and J.~Choi, \emph{Zeta and $q$-Zeta Functions and Associated Series and
Integrals}, Elsevier, Amsterdam, 2012.

\bibitem{SutherlandSchanuel}
A.~V.~Sutherland, Schanuel's conjecture: verification status, web page, MIT, updated
December 19, 2026, \url{https://math.mit.edu/~drew/schanuel/}.

\bibitem{SutherlandZeta}
A.~V.~Sutherland, $p$-adic Schanuel, Leopoldt, zeta values and periods: verification status,
web page, MIT, updated December 14, 2026, \url{https://math.mit.edu/~drew/leopoldt/}.

\bibitem{TallaWaffo}
L.~R.~Talla Waffo, Perspectives on the arithmetic nature of the ratios $\zeta(2n+1)/\pi^{2n+1}$
and $\beta(2n)/\pi^{2n}$, preprint, arXiv:2511.02843v3, 2026.


\bibitem{Tang}
Q.~Tang, \emph{zeta2-zeta3-linear-independence}: a Lean~4 formalization of the linear
independence of $1$, $\zeta(2)$ and $\zeta(3)$ over $\Q$, GitHub repository, 2026,
\url{https://github.com/dtq1997/zeta2-zeta3-linear-independence}.

\bibitem{vdPoorten}
A.~van der Poorten, A proof that Euler missed\dots\ Ap\'ery's proof of the irrationality of
$\zeta(3)$, \emph{Math. Intelligencer} \textbf{1} (1979), 195--203.

\bibitem{WeiI}
J.~D.~Wei and G.~Wei, Odd zeta values and the secant kernel, I: Cyclotomic approximants
from the discrete cosine transform, preprint, arXiv:2612.03542, 2026.

\bibitem{Zudilin}
W.~Zudilin, One of the numbers $\zeta(5),\zeta(7),\zeta(9),\zeta(11)$ is irrational,
\emph{Russian Math. Surveys} \textbf{56} (2001), 774--776.

\bibitem{Zudilin07}
W.~Zudilin, Approximations to -, di- and tri-logarithms, \emph{J. Comput. Appl. Math.}
\textbf{202} (2007), no.~2, 450--459.

\end{thebibliography}
